\documentclass{amsart}
\usepackage[pagebackref=false,colorlinks=false, pdfstartview=FitV, linkcolor=blue,citecolor=red, urlcolor=blue]{hyperref}

\usepackage{amsmath,amsthm,amssymb,verbatim,mathrsfs,tikz-cd}%
\usepackage{color}

\newtheorem{thm}{Theorem}[section]
\newtheorem{cor}[thm]{Corollary}
\newtheorem{lem}[thm]{Lemma}
\newtheorem{prop}[thm]{Proposition}
\newtheorem{con}[thm]{Conjecture}

\newtheorem{theorema}{Theorem}

\theoremstyle{definition}

\theoremstyle{definition}

\newtheorem{rem}[thm]{Remark}

\newcommand\be{\begin{equation}}
\newcommand\ee{\end{equation}}
\newcommand\bee{\begin{equation*}}
\newcommand\eee{\end{equation*}}
\newcommand\ben{\begin{enumerate}}
\newcommand\een{\end{enumerate}}

\def\G{\ensuremath {{\mathbb G}}}
\def\CC{\ensuremath {{\mathbb C}}}
\def\H{\ensuremath {{\mathcal H}}}
\def\I{\ensuremath {{\mathcal I}}}

\def\F{\ensuremath {{\mathcal F}}}
\def\SF{\ensuremath {{\mathcal{SF}}}}
\def\A{\ensuremath {{\mathbb A}}}

\def\P{\ensuremath {{\mathscr P}}}
\def\E{\ensuremath {\mathcal E}}
\def\L{\ensuremath {\mathscr L}}

\def\D{\ensuremath {\mathcal D}}
\def\C{\ensuremath {\mathscr C}}

\def\K{\ensuremath {\mathcal K}}
\def\G{\ensuremath {\mathcal G}}
\def\M{\ensuremath {\mathscr M}}

\def\T{\ensuremath {\mathscr T}}
\def\SI{\ensuremath {S\mathcal{I}}}
\def\PI{\ensuremath {P\mathcal{I}}}

\def\g{\ensuremath {\mathfrak g}}

\def\O{\ensuremath {\mathscr O}}

\def\a{\ensuremath {\mathfrak a}}
\def\tr{\ensuremath {\textnormal{tr}}}
\def\vol{\ensuremath {\textnormal{vol}}}
\def\GL{\ensuremath {\mathrm{GL}}}

\def\bs{\ensuremath {\backslash}}

\def\temp{\ensuremath {\mathrm{temp}}}
\def\el{\ensuremath {\mathrm{ell}}}
\def\orb{\ensuremath {\mathrm{orb}}}
\def\disc{\ensuremath {\mathrm{disc}}}
\def\unit{\ensuremath {\mathrm{unit}}}
\def\ram{\ensuremath {\mathrm{ram}}}
\def\reg{\ensuremath {\mathrm{reg}}}
\def\out{\ensuremath {\mathrm{Out}}}
\def\ad{\ensuremath {\mathrm{ad}}}

\def\adm{\ensuremath {\mathrm{adm}}}

\def\prim{\ensuremath {\mathrm{prim}}}

\def\cusp{\ensuremath {\mathrm{cusp}}}
\def\aut{\ensuremath {\mathrm{aut}}}

\numberwithin{equation}{section}

\title[A primitive trace formula]{A primitive trace formula: General expansions}
\author{Tian An Wong}
\email{tiananw@umich.edu}
\subjclass[2020]{22E55  (primary), 11R39 (secondary). }
\keywords{Stable transfer, primitive trace formula}

\begin{document}
\begin{abstract}
We establish a framework for the primitisation of the stable trace formula. In the local setting, we introduce the notion of primitive distributions, and using these we provide the constructions needed to describe a primitive trace formula. In the global setting, under certain natural assumptions including an analogue of the weighted fundamental lemma, we obtain a primitisation of the unramified terms on either side of the stable trace formula. Furthermore, assuming local Langlands, we primitise the terms $M=G$ in the trace formula.
\end{abstract}

\maketitle

\tableofcontents \addtocontents{toc}{\protect\setcounter{tocdepth}{1}}

\section{Introduction}


\subsection{The primitisation of the trace formula}

There are now several ideas under the name of what is called Beyond Endoscopy. This article concerns aspects of Langlands' original formulation of it \cite{BE}, and more precisely Arthur's reinterpretation of Langlands' ideas in the context of the stable trace formula \cite{problems}. To describe it informally, let $G$ be a connected reductive group over a number field $F$.  The invariant trace formula is an invariant linear form $I^G$ on $G$ given by an identity of spectral and geometric distributions. The stabilisation of the trace formula is a decomposition of $I^G$ into stable linear forms $S^{G^e}$ on a collection of smaller groups $G^e$ known as elliptic endoscopic groups associated to $G$, hence
\[
I^G(f) = \sum_{G^e} \iota(G,G^e) \hat S^{G^e}(f^e)
\]
for a suitable test function $f$ on $G$. The function $f^e$ is known as the endoscopic transfer or Langlands-Shelstad transfer $f\to f^e$ from $G$ to $G^e$, characterised by an identity of (stable) orbital integrals. The stabilisation of the trace formula has led to important results in harmonic analysis and arithmetic geometry. 
The decomposition above amounts to a comparison of $I^G$ and $S^{ G^e}$ as one ranges over the groups $G^e$. This process involved, among many things, the proof of the (weighted) fundamental lemma, which implies the endoscopic transfer and allows for comparison at the level of orbital integrals, i.e., unstable orbital integrals with stable orbital integrals.

In order to access general cases beyond endoscopy, Arthur \cite[\S2]{problems} described the following conjectural decomposition of the stable trace formula, parallel to the above, 
\[
S^{G}(f) = \sum_{G'}\iota(G,G') \hat{P}^{{G}'}(f'),
\]
where now the $G'$ are generalisations of $G^e$, which we shall call mesoscopic data. (Crucially, Arthur's proposed decomposition only concerns the smaller distribution $S^G_\text{cusp}(f)$. We choose to work here with the full $S^G(f)$ because of the difficulties involved in isolating $S^G_\text{cusp}(f)$, supported by the expectation that nontempered representations on $G$ are also expected to be lifts from smaller groups.\footnote{A more general $r$-stable trace formula was also proposed by Arthur, which is analogous to establishing a twisted trace formula from $I^G(f)$, whereas the primitisation of $S^G(f)$ is analogous to the stabilization of $I^G(f)$. See \cite{wstf} for a discussion of the former.})

There is much about this decomposition that is yet unknown or undefined. The stable linear form $P^G$ is to be primitive in the sense that it is supported on the automorphic spectrum of $G$ that does not consist of any transfers from smaller groups $G'$. It does not yet have a geometric characterisation; moreover this property is intimately connected to functoriality. The transfer $f\to f'$ is called the stable transfer, in contrast to the endoscopic transfer $f^e$. Once again the decomposition above should amount to a comparison of $S^G$ with $P^{G'}$ as one ranges over the groups $G'$. This process will now involve the comparison of stable orbital integrals with stable ones. But beyond these rough descriptions, not much else is known about the decomposition of $S^G$, even conjecturally.


\subsection{This paper}

In this paper, we make a modest first step towards establishing an explicit primitisation of $S^G(f)$. 
Recall that the stable trace formula is an equality of stable distributions on a quasisplit reductive group $G(\A)$ over the adele ring of a number field $F$, taking the form
\begin{align*}
S^G(f)&=  \sum_{M\in\L}|W^M_0||W^G_0|^{-1}\int_{\Phi(M,V,\zeta)}b^{M}(\phi)S_M(\phi,f)d\phi\\
&= \sum_{M\in\L}|W^M_0||W^G_0|^{-1}\sum_{\delta\in\Delta(M,V,\zeta)}b^{M}(\delta)S_M(\delta,f).
\end{align*}
More generally, with an eye towards $r$-trace formulas, we shall consider the {\em weighted} stable trace formula \cite{wstf}; in this case the global coefficients will be replaced with weighted versions $b_{r,s}^M$, where $r$ is a finite-dimensional representation of $^LG$ and $s \in \CC$ with Re$(s)$ large enough, thus
\begin{align*}
S^G_{r,s}(f)&=  \sum_{M\in\L}|W^M_0||W^G_0|^{-1}\int_{\Phi(M,V,\zeta)}b^{M}_{r,s}(\phi)S_M(\phi,f)d\phi\\
&= \sum_{M\in\L}|W^M_0||W^G_0|^{-1}\sum_{\delta\in\Delta(M,V,\zeta)}b^{M}_{r,s}(\delta)S_M(\delta,f),
\end{align*}
Notably, the local distributions remain the same. The meromorphic continuation of the distribution $S^G_{r,s}$ to $s=1$ represents an $r$-stable trace formula in the sense of \cite{problems}, but we will not require it here. Indeed, a key to our proposed strategy here is that the primitization of the trace formula is a {\em distinct} problem from that of establishing an $r$-trace formula.

While Arthur has pointed out it is possible to define the required linear forms inductively by simply setting
\[
P^G_{r,s}(f) = S_{r,s}(f) - \sum_{G'\neq G}\iota(G,G') \hat{P}^{\tilde G'}_{r,s}(f'),
\]
what we need is a genuine trace formula associated to $P^G(f),$ namely, an identity of spectral and geometric distributions.  Our anticipated primitive trace formula will take the parallel form
\begin{align}\label{PG}
P^G_{r,s}(f)&=  \sum_{M\in\L}|W^M_0||W^G_0|^{-1}\int_{\Psi(M,V,\zeta)}c^{M}_{r,s}(\psi)P_M(\psi,f)d\psi\\
&= \sum_{M\in\L}|W^M_0||W^G_0|^{-1}\sum_{\rho\in P(M,V,\zeta)}c^{M}_{r,s}(\rho)P_M(\rho,f),\notag
\end{align}
where $P_M$ are to be  families of primitive distributions on $G$, while $\Psi(M,V,\zeta)$ and $P(M,V,\zeta)$ are bases on which the primitive distributions will be supported. Of course, we are in no position to prove this. 
The modest goal of this paper is to simply construct the relevant objects that appear in this formula and, under the conjectures below, prove that the unramified terms in the stable trace formula can indeed be primitised as expected. The constructions naturally rest on the notion of stable transfer, the local theory having been developed in \cite{transfer}. We shall also formulate conjectural statements that should ultimately yield the primitisation the trace formula, taken as assumptions below.
\ben
\item[(1)] The refined local Langlands conjecture in the nonarchimedean case. We shall use this to formulate stable transfer and the stable geometric transfer factors $\Theta_{\tilde\xi'}(\delta',\delta)$.  (In particular, this is unconditional for $G=\GL_n$ and other classical groups for which the endoscopic classification is complete.) 
\item[(2)] A stable weighted fundamental lemma, Conjecture \ref{conjfl}. This plays the role of the weighted fundamental lemma in the stable trace formula, and will be needed to primitise the geometric side of the stable trace formula.
\item[(3)] A parallel Conjecture \ref{conjsp}, a decomposition of certain automorphic $L$-functions needed to primitise the spectral side of the stable trace formula. It is likely the simplest conjecture to be proved among the three.
\een
Because we are taking the stable trace formula our starting point, we also require the weighted fundamental lemma which was proved in \cite{CL} for split groups, and the nonsplit case is recently given in \cite{dube}.

We now give an impressionistic description of the main results of this paper. Let $\H(G,V,\zeta)$ be the $\zeta^{-1}$-equivariant Hecke algebra of $G_V=G(F_V)$, following \cite{STF1}, where $\zeta$ is an automorphic character of a fixed central induced torus $Z_V$ of $G_V$. The primitive bases $\Psi(M,V,\zeta)$ and $P(M,V,\zeta)$ are defined in \S\ref{global}, the new coefficients $c^{M}_{r,s}$ are defined in \eqref{cgdef} and \eqref{cgdef2}, while the linear forms $P_M$ are defined in \eqref{PMgeo} and \eqref{PMspec}. To state our main theorem, we shall admit the following as an assumption, though it really is the final theorem in the primitisation of the trace formula. We use it here only to give a clean summary of our results.
\ben
\item[(4)] 
The distributions $c^M_{r,s}$ and $P_M$ are primitive, i.e., they are supported on $\Psi(M,V,\zeta)$ and $P(M,V,\zeta)$.  The statements for $P_M$ are stated as Conjectures \ref{pgeom} and \ref{pspec}, while those for $c^M_{r,s}$ are simply taken as assumptions in Corollaries \ref{corgeom} and \ref{corspec} respectively.
\een
This final assumption is really the analogue of the main local and global theorems of \cite{STF1} (and \cite{wstf} in the weighted case) that provide the stabilisation of the trace formula, showing that $b^M_{r,s}$ and $S_M$ are stable. It should be seen as statements for the full primitisation of the trace formula, what one finally seeks to prove in this context. 
We can then summarise our main result as follows.
\begin{theorema}
If $(1)-(4)$ hold, then $S^G_{r,s}(f)$ has a decomposition
\[
S^G_{r,s}(f) = \sum_{G'}\iota(G,G') \hat{P}_{r,s}^{\tilde G'}(f'),\qquad f\in \H(G,V,\zeta),
\]
where $P^G$ has parallel expansions given by \eqref{PG}. 
\end{theorema}

\noindent As the analogy above with the stabilisation of the trace formula suggests, our approach to primitisation will closely follow Arthur's stabilisation \cite{STF1} in spirit, but the context differs in that we now require a theory of stable transfer, which we must develop along the way. The main theorem will be proved in \S\ref{urg} and \S\ref{urs}, as a result of Lemma \ref{orbgeom} and Corollary \ref{corgeom} for the geometric expansion and Lemma \ref{unitspec} and Corollary \ref{corspec} for the spectral expansion respectively. These follow in a rather straightforward manner with assumptions (1)--(4) together with stable transfer. Also, we note that the terms corresponding to $M=G$ in \eqref{PG} can be primitised only assuming (1), given in Lemmas \ref{geomlemc} and \ref{speclemc} for the geometric and spectral expansions respectively.

That the formal structure of the primitisation of the trace formula resembles stabilisation was observed by Arthur \cite{problems}. But the details have never been worked out. As such, one of the key contributions of this paper is that we provide explicitly for the first time the necessary constructions, including the notion of stable transfer and primitive distributions in the setting of the stable trace formula. Furthermore, we have formulated here precise conjectural statements required to establish the primitive trace formula. More detailed study may require some modifications of our definitions or framework, but we hope that this will provide something of a roadmap that can be continuously refined and clarified.   

\section{Preliminaries}
\label{data}

\subsection{Definitions}

We now proceed to the  general case. We shall generally use the definitions and notation as in \cite{transfer}.  Let $F$ be a field of characteristic zero, with an algebraic closure $\bar{F}$. Let $G$ be a quasisplit connected reductive group over $F$. We denote by $\L(M)$ the collection of Levi subgroups of $G$ containing $M$, $\L^0(M)$ the subset of proper Levi subgroups in $\L(M)$, and $\P(M)$ the collection of parabolic subgroups of $G$ containing $M$. Let $A_M$ be the maximal split torus in the centre of a Levi subgroup $M$ of $G$. We then identify the Weyl group of $(G,A_M)$ with the quotient of the normaliser of $M$ by $M$, thus
\[
W(M)=W^G(M)= \text{Norm}_G(M)/M.
\]
If $M_0$ is a minimal Levi subgroup of $G$, which we shall assume to be fixed, and denote $\L=\L(M_0), \P=\P(M_0), \L^0=\L^0(M_0),$ and $W^G_0=W^G(M_0)$. Also write $P_0$ for a minimal parabolic (i.e., Borel) subgroup containing $M_0$. Also, we fix a maximal compact subgroup $K$ of $G(F)$, which is hyperspecial when $F$ is nonarchimedean and $G$ unramified over $F$. 

Recall that a {\em mesoscopic datum} is a connective reductive group $G$ over $F$, representing a tuple $(G',\G',\xi')$, where 
\ben
\item 
$G'$ is a connected quasisplit reductive group over $F$,
\item
$\G'$ is a split extension 
\[
1 \to \hat G' \to \G'\to W_F \to 1
\]
such that the homomorphism $W_F\to \text{Out}(\G')$ given by this extension coincides with the homomorphism $W_F\to\text{Out}(\hat G')$,
\item
$\xi'$ is an admissible $L$-embedding of $\G'$ into $^LG$. 
\een
As usual, we shall use $G'$ to stand in for the triple itself. Denote by $G'_{\xi'}$ the connected quasisplit reductive group whose dual group is equal to $\hat{G}_{\xi'} = \xi'(\G') \cap \hat{G}$.  In contrast to the endoscopic setting, it will be important to distinguish between the groups $G'$ and $G'_{\xi'}$. 
We say that a mesoscopic datum $G'$ is \emph{elliptic} if 
the connected component of $\Gamma$-invariants of the centres satisfy $(Z(\hat{G}'_{\xi'})^\Gamma)^0 = (Z(\hat{G})^\Gamma)^0$. The latter condition is also equivalent to the property that 
\[
\left|\text{Cent}(\xi'(\G'),\hat{G})/Z(\hat{G})^\Gamma\right|<\infty,
\]
where $\text{Cent}(\xi'(\G'),\hat{G})$ is the centralizer of $\xi'(\G')$ in $\hat G$, and $Z(\hat G)$ the centre of $\hat G$. 

We shall fix an auxiliary datum $(\tilde{G}',\tilde\xi')$ where $\tilde{G}'\to G'$ is a $z$-extension, by which we mean a split central extension of $G'$ by an induced torus $\tilde{C}'$, and $\tilde\xi':\G'\to {^L\tilde{G}'}$ is an $L$-embedding. Fix also a central datum $(Z,\zeta)$, where $Z$ is a central induced torus of $G$, and $\zeta$ is a admissible character of $Z(F)$ if $F$ is local and a character of $Z(F)\backslash Z(\A)$ if $F$ is global. We also choose $\tilde Z$ and $\tilde\zeta$ on $\tilde G$ to be compatible with this datum.

In the endoscopic case, we have an ordinary endoscopic datum $(G^e,\G^e,s^e,\xi^e)$, where $s^e$ is a semisimple element in $\hat{G}$ satisfying certain assumptions. The associated auxiliary endoscopic datum $(\tilde{G}^e,\tilde\xi^e)$ is defined similarly. We shall generally indicate endoscopic objects with the superscript $^e$, and `stable' objects with $'$.

\subsection{Unramified mesoscopic data and global finiteness}

Let $\O_F$ be the ring of integers of $F$. Recall that $G$ is unramified over $F$ if $G(\O_F)$ is hyperspecial and $G$ splits over an unramified extension of $F$. We shall call a mesoscopic datum $(G',\G',\xi')$ {\em unramified} if $G'$ is unramified over $F$, $\G' \simeq {^LG'}$ is the $L$-group of $G'$, and $\xi$ descends to some finite unramified extension $E/F$, in the sense that the following commutative diagram holds:
\begin{center}
\begin{tikzcd}
^LG' \arrow[rr, "\xi'"] \arrow[d, "\varphi_{G'}"]        &  & ^LG \arrow[d, "\varphi_G"]      \\
\hat{G}'\rtimes\text{Gal}(E/F) \arrow[rr, "\xi'_0"] &  & \hat{G}\rtimes\text{Gal}(E/F)
\end{tikzcd}
\end{center}
where the maps $\varphi_{G'},\varphi_G$ are induced by the canonical projection $W_F\to \text{Gal}(E/F).$ 

\begin{lem}
Let $G,G'$ be unramified connected reductive groups over $F$, equipped with an embedding $\xi'_0:\hat{G}'\to G$. Then there is a canonical class of admissible $L$-embeddings of $^LG'\to {^LG}$ such that $(G',{^LG}',\xi')$ is an unramified mesoscopic datum.
\end{lem}

\begin{proof}
The group $^LG'$ is defined by $\hat{H}\rtimes\text{Gal}(E/F)$ some unramified extension $E/F$. Let $\sigma$ be a generator of {Gal}$(E/F)$. 
Let $\omega(\sigma)$ be an element in the Weyl group such that $\sigma$ acts on $\hat{G}'$ as conjugation by $\omega(\sigma)\rtimes \theta \in {^LG}$ with $\theta$ outer in $\hat{G}$. We may also assume that $\omega(\sigma)$, $\sigma$, and $\theta$ act as automorphisms of extended Dynkin diagrams and stabilise $(\hat{B}',\hat{T}')$. Then we can choose a representative $w$ 
as in \cite[\S2]{LS} that also stabilises $(\hat{B}',\hat{T}')$, such that $w^{[E:F]}$ has order 2. For each orbit $O_i$ of the simple roots of $G'$ generated by $w$, we choose an element $t_i\in \hat{T}'$ of finite order such that $\alpha(t_i)=1$ for any $\alpha\not\in O_i$ and for which there exists root vectors $\{X_\alpha\},\alpha\in O_i$ stable under $t_iw$. Then $w' = w\prod t_i $ is of finite order, say $k$, and stabilises the set of root vectors for simple roots of $\hat{G}'$. Finally, let $E'$ be a finite extension of degree $k$ and $\sigma'$ a generator of Gal$(E'/F)$ over $\sigma$. We can then extend the embedding 
\[
\xi_0:\hat{G}'\rtimes \text{Gal}(E'/F)\to \hat{G}\rtimes \text{Gal}(E'/F)
\]
by sending $\xi_0(\sigma')=w'$. This determines $\xi'$ in the commutative diagram above.
\end{proof}

Thus if $G$ and $G'$ are unramified, we can take $\tilde{G}' = G'$. But the embeddings $\tilde\xi'$ must still be chosen as an $L$-isomorphism of $\G'$ with $^LG'$ that is uniquely determined up to the action of $H^1(\Gamma_\text{un},Z(\hat{G}'))$, where $\Gamma_\text{un}$ is the Galois group of the maximal unramified extension of $F$.

Let us briefly make note of a global consequence. We can of course define global mesoscopic datum in the same manner. We reserve $G$ and $F$ for the local objects we are considering, and denote by $\dot{G}$ a reductive group over a global field $\dot F$. Let $V$ be a finite set of valuations of $\dot F$ containing all the archimedean places, and let $\F(\dot G)$ denote the set of isomorphism classes of global mesoscopic data of $G$, that is, isomorphism classes of tuples $(\dot G',\dot \G',\dot\xi')$. The following finiteness property will be important for applications to the global trace formula.

\begin{lem}
\label{finite}
There are finitely many $\dot G'\in \F(\dot G)$ unramified outside $V$. 
\end{lem}

\begin{proof}
We may assume that $\dot G'$ is elliptic over $\dot F$. Each isomorphism class $\dot G'$ has a representative with a torus ${\dot T}'_{\xi'} \simeq {\dot T}$. For each fixed $\hat{\dot T}'_{\xi'}$, there are only a finite number of possible Borel pairs $(\dot B'_{\xi'},\dot T'_{\xi'})$ that determine the group $\dot G'_{\xi'}$. Since we are considering the datum up to isomorphism, to each Borel pair we may assume the associated pinning to also be fixed. Then as regards the split extension $\dot\G'$ given by the homomorphism 
$
W_F\to \Gamma\to \text{Out}_{\dot G}(\hat{\dot G}),
$
we note that there are only finitely many homomorphisms from $\Gamma$ to a finite group that are unramified outside of $V$ \cite[Lemme 8.13]{debut}. Finally, to each $\dot\G'$ there exist only finitely many admissible $L$-embeddings into $^L{\dot G}$ such that  $\text{Cent}(\dot\G',\hat{\dot G})/Z(\hat{\dot G})^\Gamma$ is finite. 
\end{proof}

Let $v$ be any valuation of $\dot F$. Then $\dot{G}'$ determines a local mesoscopic datum $\dot{G}'\in \F(\dot{G}_v)$. In choosing a global auxiliary datum $(\dot{\tilde G}',\dot{\tilde\xi}')$ and central datum $(\dot{Z},\dot{\zeta})$, where $\dot\zeta$ is a character of $\dot{Z}(\dot{F})\bs\dot{Z}(\A)$, which pulls back to $(\dot{\tilde Z},\dot{\tilde\zeta})$ on $\dot{\tilde G}$. Suppose that if $\dot G_v$ and $\dot\zeta_v$ are unramified, and $f_v$ is the element in a hyperspecial Hecke algebra determined by $\dot\zeta_v$, then $\dot f'_v$ vanishes unless $\dot G'_v$ is also unramified. The analogous result holds in endoscopy, and reduces the consideration to the unramified places in the following sense. Assuming the existence of the stable transfer for every unramified place $v$, we obtain a map $\dot{f}_v\to \dot{f}'_v$ from $\H(\dot{G}_v,\dot{\zeta}_v)$ to $\SI(\tilde{G}'_v,\dot{\tilde\zeta}_v)$, the latter defined in \cite[\S6]{transfer} (also \cite[\S1]{STF1}). Putting the local transfer maps together, we obtain a global transfer map $\dot f\to f'$ from  $\H(\dot{G}(\A),\dot{\zeta})$ to $\SI(\tilde{G}'(\A),\dot{\tilde\zeta})$. It follows then from Lemma \ref{finite} that for any $\dot f$, there are only finitely many $\dot G'\in\F(\dot G)$ with $\dot f'\neq 0$.

\section{Primitive distributions and weighted stable transfer}
\label{prims}

In this section we let $F$ be a local field of characteristic zero.

\subsection{Primitive parameters}
\label{primpar}

Now let $G$ be a general connected reductive group, and consider the local Langlands correspondence for $G$. Let $\phi\in\Phi(G)$. The centraliser $S_\phi = \text{Cent}_{\hat{G}}(\phi(L_F))$ in $\hat{G}$ of the image of $\phi$ is a complex reductive subgroup of $\hat{G}$. If $\phi$ is replaced by another representative $\phi_1$ of its equivalence class in $\Phi(G)$, there is an isomorphism from $S_{\phi_1}$ onto $S_\phi$ uniquely determined up to conjugacy in $S_\phi$. We write ${S}_{\phi,\ad} = S_\phi/Z(\hat{G})^\Gamma$, which is a reductive subgroup of the adjoint group $\hat G_\ad$ of $\hat{G}$, and is related to the behaviour of $\Delta$ transfer families \cite[\S2]{Lnote}. The group of connected components $\pi_0(S_{\phi,\ad})$ is a finite group determined up to inner automorphism by the class of $\phi$ in $\Phi(G)$. If $G$ is quasisplit over $F$, one expects an injective map from $\Pi_\phi$ to the set of irreducible representation Irr$(\pi_0(S_{\phi,\ad})$ that governs the internal structure of $\Pi_\phi$. More generally, let $G$ be a reductive group over $F$ with quasisplit inner form $G^*$. Let $\bar{G}^*=G^*/Z$, and let $S^+_\phi = S_\phi\times_{\hat{G}^*}\hat{\bar{G}}^*,$ which is the preimage of $S_\phi$ under the isogeny $\hat{\bar{G}}^*\to \hat{G}^*$. Then the refined local Langlands conjecture, formulated in \cite[Conjecture G]{kal} is stated in terms of Irr$(\pi_0(S^+_\phi))$.

A general element in $\Phi^+(G)$ can be represented by $\phi_z(w) = \phi(w)z^{\text{ord}(w)}$ for $w\in L_F$ if $F$ is nonarchimedean, where $\phi\in\Phi(G) = \Phi_\temp(G)$ and $z$ is a suitable point in $S^0_\phi$. By the Langlands correspondence for split tori, we can identify $z$ with an unramified quasicharacter of a Levi subgroup of $G$ whose $L$-group contains the Im$(\phi)$. If $\phi$ is chosen suitably, one expects a bijection from $\Pi_\phi\to\Pi_{\phi_z}$ obtained by taking
Langlands quotients of corresponding deformations of tempered representations $\pi$ by $z$. It suffices then to focus our study on $\Phi(G)$.

Let $\Phi_2(G)$ be the set of $\hat{G}$-orbits of parameters that are cuspidal, meaning the image of $L_F$ is contained in no parabolic subgroup. There is a canonical decomposition
\[
\Phi(G) = \coprod_{\{M\}}\Phi_2(M)/W(M).
\]
Any parameter $\phi\in\Phi(G)$ has a central character $\zeta$ on $Z(F)$, whose Langlands parameter is given by the composition of $\phi$ with the projection $^LG\to {^LZ}$. The set $\Phi(G)$ then decomposes into the union over $\zeta$ of the subsets $\Phi(G,\zeta)$ with central character $\zeta$. 

Now let us say $\phi \in\Phi(G)$ is \emph{primitive} if it does not factor through the image of any $\tilde\xi'(\tilde G')$ in $\hat{G}$ for any $G'\in\F(G)$. Let $\Psi_2(G)\subset \Phi_2(G)$ be the set of equivalence classes of primitive Langlands parameters, and define also 
\[
\Psi(G) = \coprod_{\{M\}}\Psi_2(M)/W(M).
\]
There is a parallel decomposition of $\Psi(G)$ into the union over $\Psi(G,\zeta)$ consisting of primitive parameters with central character $\zeta$. Applying the local Langlands correspondence, we have a decomposition
\be
\label{primphi}
\Phi(G) = \bigcup_{G'\in\F(G)}\Psi(G')
\ee
which is not necessarily disjoint.
We write $\Psi(G',G)$ for the Aut$_G(G')$-orbits in $\Psi(G')$.

\begin{rem}
\label{thick}
In principle, a spectral characterisation of primitive parameters is available in the global case of tempered automorphic representations, using the multiplicity of the trivial representation in $r\circ\xi'$ as we range over $r$ and $\xi'$. Langlands calls an automorphic representation $\pi$ thick or hadronic if $m(\pi,r)$, the order of $L(s,\pi,r)$ at $s=1$ (assuming meromorphic continuation) is always equal to the number of times the trivial representation of $^LG$ is contained in $r$. It is well known from \cite{AYY} that the dimension datum does not uniquely determine the group $G'$ (up to isomorphism), leaving open the possibility that a parameter on $G$ could arise from primitive parameters on different groups $G'_1$ and $G'_2$. We refer to the recent work \cite{Y} for a potential solution to the problem.
\end{rem}

\subsection{Primitive subspaces}
\label{PI}

We recall the transfer spaces $\SI(G,\zeta)$ in \cite[\S6]{transfer}. Let now $\F^0(G)$ be the complement of $G^*$ in $\F(G)$. 
In view of the character identity that characterises the transfer mapping (c.f. \cite[\S5]{transfer}), we can define a subspace $P\F(G,\zeta)$ of stable distributions in $S\F(G,\zeta)$, that do not lie in the preimage of the stable spectral transfer
\[
f'(\phi') = f^G(\tilde\xi'\circ\phi'),
\]
 for any datum $G'\in\F^0(G)$ as above, and which we shall call primitive. By the surjective mapping of $\F(G,\zeta)$ onto $\I_\cusp(G,\zeta)$, we denote by $P\I_\cusp(G,\zeta)$ the image of $P\F(G,\zeta)$ in $\SI_\cusp(G,\zeta)$, which we again call primitive. The following characterisation is is a simple consequence of our definitions. We then define also the larger space
\[
P\I(G,\zeta) = \bigoplus_{\{M\}}P\I_\cusp(M,\zeta)^{W(M)}.
\]
Recall that we may view  $\SI(G,\zeta)$ as the space of functions generated by stable orbital integrals $f^G$. We denote by $\H_\prim(G,\zeta)$ the preimage of $P\I(G,\zeta)$ in $\H(G,\zeta)$, and note that if $f \in \H_\prim(G,\zeta)$, then $f \in P\I(\tilde G,\tilde\zeta)$.

\begin{lem}
 $P\I_\cusp(G,\zeta)$ is supported on the set of primitive parameters $\Psi_2(G,\zeta)$.
\end{lem}

\begin{proof}
The surjective map from $\F(G,\zeta)$ to $\I_\cusp(G,\zeta)$ is given by assigning to any $D\in\F(G,\zeta)$ the elliptic part 
\[
I_\el(D,\gamma) = \begin{cases} I(D,\gamma), & \gamma\in\Gamma_\el(G) \\ 0, &\text{otherwise}\end{cases},
\]
of its normalised character $I(D,\gamma) = |D(^G(\gamma)|^{1/2}\Theta(D,\gamma)$. By \cite[\S3]{etc} (also \cite[\S4]{LCR}), it has a canonical linear section defined by the subset $T_\el(G,\zeta)$ of $\F(G,\zeta)$ whose image in $\I_\cusp(G,\zeta)$ forms a basis. Similarly, we have a surjective map from $S\F(G,\zeta)$ to $\SI_\cusp(G,\zeta)$ given by
\[
S_\el(\phi,\gamma) = \begin{cases} S(\phi,\delta), & \delta\in\Delta_\el(G) \\ 0, &\text{otherwise}\end{cases},
\]
for any $\phi$ belonging to the basis $\Phi_2(G,\zeta)$ of $\SF_\cusp(G,\zeta)$ by by \cite[\S5]{LCR} in the nonarchimedean case, while the archimedean case follows as a result of the preceding statement and \cite[Lemma 3.1]{transfer}.

By definition, $P\F(G,\zeta)$ is the subspace of $S\F(G,\zeta)$ defined to be the complement of preimages of the transfer mapping $f\to f'$ for $G'\in \F^0(G)$. It is generated by the $\phi\in\Phi_2(G,\zeta)$ such that for any $f\in\H(G,\zeta)$, the stable character $f^G(\phi)$ is not equal to $f'(\tilde\xi\circ\phi)$ for any $G'\in \F^0(G)$. It follows from the definitions that the image of $P\F(G,\zeta)$ in $\SI_\cusp(G,\zeta)$, which is equal to $P\I_\cusp(G,\zeta)$, is given by characters $S_\el(\phi,\gamma)$ for $\phi\in\Psi_2(G,\zeta)$. In other words, $P\I_\cusp(G,\zeta)$ is generated by irreducible characters supported on the set of primitive parameters $\Psi_2(G,\zeta)$.
\end{proof}

Applying \eqref{primphi}, we have a decomposition
\[
\SI_\cusp(G,\zeta) = \bigcup_{G'} P\I_\cusp(\tilde G',\tilde\zeta')
\]
that is not necessarily disjoint. 
We say a linear form $P$ on $\H(G,\zeta)$ is {\em primitive} if its value at $f$ depends only on $f'$ for $G'=G^*$, and for $G$  quasisplit, there is a unique linear form $\hat{P}$ on $P\I(G^*,\zeta^*)$ associated to $P$ such that 
\[
\hat{P}(f^*) = P(f)
\]
for any $f\in \H(G,\zeta)$.

The geometric analogue of $\Psi(G)$ must be defined rather indirectly, as we do not  have an intrinsic definition of primitivity for conjugacy classes. We shall give two equivalent constructions. First, it is known that $f^G$, regarded as both a linear function on $\Phi(G,\zeta)$ and $\Delta(G,\zeta)$ mutually determine each other.  We then define $P_\el(G,\zeta)$ to be the subset of $\Delta(G,\zeta)$ determined by $\Psi_2(G,\zeta)$. In particular, invariant (and consequently also stable) orbital integrals are supported on characters, in the sense that they vanish for $f$ such that $f^G=0$ on all $\phi\in \Phi(G,\zeta)$. We furthermore say call a distribution $P$ to be supported on primitive characters if $P(f)=0$ for all $f$ such that $f^G = 0$ on all $\phi\in\Psi(G,\zeta)$.  We can thus view $P_\el(G,\zeta)$ to be a basis for the subspace of $P\D(G,\zeta)$ of $S\D(G,\zeta)$ that is supported on primitive characters.

Secondly, recall that any distribution $S\D(G,\zeta)$ can be identified with a linear form on $\SI(G,\zeta)$. Let us define $P\D(G,\zeta)$ to be subspace of $S\D(G,\zeta)$ that vanish on the complement of $P\I(G,\zeta)$ in $\SI(G,\zeta)$. We then have a basis $P(G,\zeta) = \Delta(G,\zeta)\cap P\D(G,\zeta)$. Similarly we have $P_\el(G,\zeta)$ from taking intersection with $\Delta_\el(G,\zeta)$ instead.

\begin{lem}
The two definitions of $P(G,\zeta)$ are equivalent. 
\end{lem}

\begin{proof}
Let $S$ be a distribution in $S\D(G,\zeta)$ that vanishes on the complement of $P\I(G,\zeta)$ in $\SI(G,\zeta)$. That means that $f^G(S) = 0$ for all $f^G$ in the complement of $P\I(G,\zeta)$. But since $P\I(G,\zeta)$ is supported on $\Psi(G,\zeta)$, this means that $f^G(S)$, so if $f^G(S) = 0$ for $f^G$ in $P\I(G,\zeta)$, then $f^G(S)$ is identically zero. So $S$ is supported on primitive characters. Conversely, suppose $S$ is supported on primitive characters but does not vanish on the complement of $P\I(G,\zeta)$. Then if $f^G(S)=0$ for all $f^G$ in $P\I(G,\zeta)$, but $f^G(S)$ is nonzero for some $f^G$ not in $P\I(G,\zeta)$, then $S$ is not supported on primitive characters.
\end{proof}

\noindent By copying the constructions of \cite[Section 3.2]{transfer}, we may also define $P^\F(G,\zeta)$ and the related spaces.

\subsection{A conjectural transfer identity (geometric)}

We shall proceed to state a stronger conjectural transfer identity than the original stable transfer. But first, we recall the endoscopic analogue when $G$ is quasisplit. For any Levi $M$ of $G$, one has the usual weighted orbital integral $I_M(\gamma,f)$ such as defined in \cite[\S4]{ArtTW}, and the subset $\E_{M^e}(G)$ of endoscopic data associated to an elliptic endoscopic datum $M^e\in \E_\el(M)$ \cite[p.227]{ArtTW}.  Define the coefficient
\[
\iota_{M}(G,G^e) = |Z(\hat M^e)^\Gamma/Z(\hat M)^\Gamma||Z(\hat G^e)^\Gamma/Z(\hat G)^\Gamma|^{-1},
\]
and $\E_{M^e}^0(G)$ the complement of $G^*$ in $\E_{M^e}(G)$. Note that $\E_{M^e}(G)$ contains $G^*$ if and only if $M^e\simeq M^*$. Now for any $\delta'\in \tilde\Delta^\E_{G,\el}(M)$, define
\[
I_M(\delta^e,f) = \sum_{\gamma\in\Gamma_{G,\el}(M)}\Delta_M(\delta^e,\gamma)I_M(\gamma,f),
\] 
where $I_M(\gamma,f)$ is a generalised weighted orbital integral. Assuming inductively that for any $M^e\in\E_\el(M),\delta^e\in\Delta_{G,\el}(\tilde{M}^e)$, and $G^e\in\E^0_{M^e}(G)$, we have defined a linear form $\hat{S}^{\tilde{G}^e}_{\tilde{M}^e}(\delta^e)$ on $\SI(\tilde{G}^e,\tilde\zeta^e)$, we then define
\[
S^G_M(M^e,\delta^e,f) = I_M(\delta^e,f)  - \sum_{G^e\in\E^0_{M^e}(G)}\iota_{M^e}(G,G^e)\hat{S}^{\tilde{G}^e}_{\tilde{M}^e}(\delta^e,f^e).
\]
Then the main Local Theorem 1 of \cite{STF1} states that $S^G_M(M^e,\delta^e,f)$ is stable and vanishes unless $M^e=M$, which relies on the fact that the Langlands-Shelstad transfer $f^e$ is stable. Finally, we set 
\[
S^G_M(\delta,f) = S^G_M(M,\delta,f),
\]
which defines a linear form $\hat{S}^{G}_{M}(\delta,) = S^G_M(\delta,f)$ on $\SI(G,\zeta)$.

Now we turn to the primitisation. For any $M'\in \F_\el(M)$, we define $\F_{M'}(G)$ to be the set of mesoscopic data $G'$ such that $\G' = \M' \hat{G}$ and $\xi'$ restricts to $\xi'_M$ on $\M'$. For any $G'\in\F_{M'}(G)$, the dual group $\hat{M}'$ of $M'$ comes with the structure of a Levi subgroup of $\hat G'$. The group $M'$ has an embedding $M'\subset G'$ for which $\hat{M}'\subset \hat G'$ is a dual Levi subgroup, determined up to $G'(F)$-conjugacy. Fixing such an embedding for each $G'$, we thus identify $M'$ with a Levi subgroup of $G'$. Moreover, given an auxiliary datum $\tilde M'$ of $M'$, we can choose an extension $\tilde G'$ of $G'$ for any $G'\in \F_{M'}(G)$ which contains $\tilde M'$ as a Levi subgroup. Define now the coefficient
\be
\label{iotam}
\iota_{M}(G,G') = |Z(\xi'_M(\M'))^\Gamma/Z(\hat M)^\Gamma||Z(\xi'(\G'))^\Gamma/Z(\hat G)^\Gamma|^{-1},
\ee
and the transform 
\be
\label{SMd}
S_M(\delta',f) = \int_{\Delta_{G,\el}(M)}\Theta_{\tilde\xi'}(\delta',\delta)S_M(\delta,f)d\delta,\qquad \delta'\in\tilde\Delta^\F_{G,\el}(M,\zeta).
\ee
Note that since $\delta'$ is elliptic, there is a unique $M' \in \F_\el(M)$ such that $\delta'$ is the image of an element in $\Delta_{G,\el}(\tilde M',\tilde\zeta')$. Furthermore, from the construction above we may consider the subset $P_{G,\el}(\tilde M',\zeta)$ and other variants by taking intersection appropriately.

Assume inductively that for any $M'\in\F_\el(M)$, $\rho'\in P_{G,\el}(\tilde{M}',\tilde\zeta')$, and $G'\in\F^0_{M'}(G)$, we have defined a linear form $\hat{P}^{\tilde{G}'}_{\tilde{M}'}(\rho')$ on $P\I(\tilde{G}',\tilde\zeta')$.  Then define
\be
\label{PMgeo}
P^G_M(M',\rho',f) = S_M(\rho',f)  - \sum_{G'\in \F^0_{M'}(G)}\iota_{M'}(G,G')\hat{P}^{\tilde G'}_{\tilde M'}(\rho',f).
\ee
To complete the inductive definition, we would have to show in the special case of $M'=M$ that the distribution
\[
P^G_M(\rho,f) = P^G_M(M,\rho,f),\qquad \rho\in P_G(M,\zeta)
\]
is primitive, that it is, it is supported on $P_G(M,\zeta)$. Only then would we have a linear form $\hat{P}^{G}_{M}(\rho)$ on $P\I(G,\zeta)$ with 
\[
\hat{P}^{G}_{M}(\rho,f) = P^G_M(\rho,f) , \qquad f\in \C(G,\zeta)
\]
that is the analogue of $\hat{P}^{G'}_{M'}(\rho')$ for $(G,M)$. 


Let $\theta$ be an $F$-isomorphism from $G$ to another $K$-group $G_1$. Then for any function $f$ on $G(F)$, we have a corresponding function $(\theta f)(x) = f(\theta^{-1}x)$ on $G_1(F)$, and also a bijection $\delta \to \theta\delta$ from $\Delta(G)$ to $\Delta(G_1)$. If $\hat\theta$ is a $\Gamma$-isomorphism dual to $\theta$, we can extend it by the identity on $W_F$ to obtain an $L$-isomorphism $^L\theta:{^LG}\to{^LG_1}$. Then $^L\theta$ maps any mesoscopic datum $G'\in \F(G)$ to a mesoscopic datum $G_1'\in \F(G_1),$ whose isomorphism class is independent of choice of $\hat\theta$. We also have an isomorphism $\theta': \tilde{G}'\to \tilde{G}'_1$ between extensions, whose orbit under right translation by Aut$_G(G')$ is also independent of choice of $\theta'$, inducing a bijection
\[
\theta': \Delta_{G,\el}(\tilde G')/\text{Out}_G(G') \to \Delta_{G_1,\el}(\tilde G'_1)/\text{Out}_{G_1}(G'_1),
\]
and taking the union over $G'$ we have a bijection $\theta^\F = \coprod_{G'}\theta'$ from $\tilde\Delta^\F_{G,\el}(G)$ to $\tilde\Delta^\F_{G_1,\el}(G_1)$. Similarly, $\theta$ maps $M$ to the Levi subgroup $M_1 = \theta M $ of $G_1$, thus giving bijections from $\Delta_{G,\el}(M)$ to $\Delta_{G_1,\el}(M_1)$ and $\tilde\Delta^\F_{G,\el}(M)$ to $\tilde\Delta^\F_{G_1,\el}(M_1)$ respectively. The same of course hold for the restrictions to the primitive subsets. 
\begin{lem}
 $P^G_M(M',\rho',f)$ depends only on the image of $\rho'$ in $\tilde P^\F_{G,\el}(M)$, and satisfies
 \[
P^{\theta G}_{\theta M}(\theta M',\theta \rho',\theta f) =  P^G_M(M',\rho',f).
\]
 \end{lem}
 
\begin{proof}
We assume inductively that the lemma holds if $G$ is replaced by any group $\tilde{G}'$ with $G' \in \F^0_{M'}(G)$. Any element $\theta'\in \text{Out}_M(M')$ extends to an outer automorphism of $\tilde G'$ in Out$_G(G')$. Then by the induction hypothesis we have
\[
\hat{P}^{\tilde G'}_{\tilde M'}(\rho',f') = \hat{P}^{\theta'\tilde G'}_{\theta'\tilde M'}(\theta'\rho',\theta'f') =\hat{P}^{\tilde G'}_{\tilde M'}(\theta'\rho',f'),
\]
where the last equality follows from the effect of the outer automorphism. From the definition \cite[(4.2)]{transfer} of the stable transfer factor, we see that $\Theta_{\tilde\xi'}(\delta',\delta)$ depends only on the image of $\delta'$ in $\tilde\Delta^\F_{G,\el}(M)$ because the same holds for the function $S'(\delta',\phi')$, which describe a basis for $\SI_\cusp(\tilde G',\tilde\zeta')$. It follows then that $S_M(\rho',f)$ and $P^G_M(M',\rho',f)$ do also. This gives the first assertion.

Moreover, by the special case of $M=G$ of \cite[Lemma 3.1(i)]{ArtTW} it follows that $f^{\theta G}(\theta \delta) = f^G(\delta)$ and thus applied to $\tilde G'$ we have $S^{\theta'\tilde G'} (\theta'\delta',\theta'\phi') = S^{\tilde G'} (\delta',\phi')$. from which we conclude that 
\[
\Theta_{\theta'\tilde\xi'}(\theta'\delta',\theta\delta) = \Theta_{\tilde\xi'}('\delta',\delta),
\]
where $\theta'\tilde\xi'$ is the $L$-embedding induced by $\theta'$, and moreover $(\theta f)' = \theta'f'$. It follows from this and the general case of \cite[Lemma 3.1(i)]{ArtTW} that 
\[
S_{\theta M}(\theta'\delta',\theta f) = S_{M}('\delta',f).
\]
Finally, applying this together with the induction hypothesis to the definition \eqref{PMgeo} of $P^G_M(M',\rho',f)$, the required identity follows.
\end{proof}

We now state the conjectural transfer identity for our geometric linear forms, suggested by the primitisation of the stable trace formula.

\begin{con}
\label{pgeom}
$P^G_M(M',\rho',f)$ is primitive, and vanishes unless $M'=M$.
\end{con}

\noindent This identity lies at the heart of the trace formula, and as such appears difficult to approach. It would likely be very useful to have a geometric characterisation of such primitive distributions.

\subsection{A conjectural transfer identity (spectral)}

We first review the distributions that occur in the spectral side of the trace formula. Recall the canonically normalised weighted character introduced in \cite[\S2]{canon},
\[
J_M(\pi,f) = \tr(\M_M(\pi,P)\I_P(\pi,f)),
\]
where $\I_P(\pi)$ is the induced representation of $G$ obtained from $\pi\in\Pi_\text{unit}(M,\zeta)$ and $\M_M(\pi,P)$ is an operator constructed in a certain way from unnormalised intertwining operators, which we shall describe below. Let $
\a_{M,F} = \{H_M(x): x\in M(F)\}.$ We can then define for any pair $(\pi,X)$ in $\Pi(M,\zeta)\times \a_{M,F}$, the distribution
\be
\label{JX}
J_M(\pi,X,f) = \int_{i\a^*_M}J_M(\pi_\lambda,f) \mathrm{e}^{-\lambda(X)}d\lambda, \qquad f\in \C(G,\zeta)
\ee
if $J_M(\pi_\lambda,f)$ is regular for $\lambda\in i\a^*_M$, for example, if $\pi$ is unitary. Whereas for more general representations $\pi\in\Pi(M,\zeta)$ we define
\[
J_M(\pi,X,f) = \sum_{P\in \ P(M) }\omega_PJ_M(\pi_{\varepsilon_P},X,f)\mathrm{e}^{-\varepsilon_P(X)},
\]
where for each $P\in\P(M)$, $\varepsilon_P$ is a small point in the positive chamber $(\a^*_P)^+$ and 
$
\omega_P = \text{vol}(\a^+_P\cap B)\vol(B)^{-1},
$
where $B$ is a ball in $\a_M$ centered at the origin. The two definitions are compatible by a contour shift. More generally, we define the function 
\[
J_{M,\mu}(\pi,X,f) = J_{M}(\pi_\mu,X,f) \mathrm{e}^{-\mu(X)}=\int_{\mu+i\a^*_M}J_M(\pi_\lambda,f)\mathrm{e}^{-\lambda(X)}d\lambda,
\]
which is locally constant as a function of $\mu\in\a^*_M$ on the complement of a finite set of affine hyperplanes.

The invariant weighted characters are then defined inductively by the relation
\[
I_M(\pi,X,f) = J_M(\pi,X,f) - \sum_{L\in \L^0(M)}\hat{I}^L_M(\pi,X,\phi_L(f)),
\]
where the map
$\phi_M$
is based on the construction in \cite[\S2]{canon} using normalised weighted characters, which we briefly recall here. Suppose first that $f$ belongs to the Schwartz space $\C(G,\zeta)$. Then $\phi_M(f)$ is defined to be the function on $\Pi_\mathrm{temp}(M,\zeta)$ such that
$
\phi_M(f,\pi)= J_M(\pi,f) = \tr(\M_M(\pi,P)\I_P(\pi,f))
$
for $P\in \P(M)$ and $\pi\in\Pi_\mathrm{temp}(M,\zeta)$. The operator 
\[
\M_M(\pi,P) = \lim_{\Lambda\to0}\sum_{Q\in\P(M)}(\M_Q(\Lambda,\pi,P))\theta_Q(\Lambda)^{-1},
\]
with 
\[
\theta_Q(\Lambda) = \vol(\a^G_M/Z(\Delta^\vee_Q))^{-1}\prod_{\alpha\in\Delta_Q}\Lambda(\alpha^\vee),
\]
is defined as part of Arthur's theory of $(G,M)$-families, where the relevant $(G,M)$-family is a tensor product of $(G,M)$-families 
\[
\M_Q(\Lambda,\pi,P)=\mu_Q(\Lambda,\pi,P)\I_Q(\Lambda,\pi,P), \qquad Q\in\P(M),\ \Lambda\in i\a^*_M
\]
defined for $\pi$ in general position. Here 
$
\mu_Q(\Lambda,\pi,P) = \mu_{Q|P}(\pi)^{-1}\mu_{Q|P}(\pi_{\frac12\Lambda}),
$
and the functions $\mu_{Q|P}(\pi_\Lambda)$ are Harish-Chandra's canonical family of $\mu$-functions.

The invariant weighted characters are stabilised as follows. Given a pair $(\phi,X)$ in $\Phi^\E(M,\zeta)\times \a_{M,F}$, define the invariant linear form 
\[
I_M(\phi,X,f) = \sum_{\pi \in \Pi(M,\zeta)} \Delta_M(\phi,\pi)I_M(\pi,X,f),
\]
where $\Delta_M(\phi,\pi)$ is the spectral transfer factor defined in \cite[\S5]{STF1}, and for $f$ in $\C(G,\zeta)$. Assuming $G$ is quasisplit, we define for $\phi^e \in \Phi(\tilde{M}^e,\tilde{\zeta}^e)$ the linear form 
\[
S^G_M(M',\phi^e,X,f) = I_M(\phi^e,X,f) -\sum_{G^e\in \E^0_{M^e}(G)}\iota_{M^e}(G,G^e)\hat{S}^{\tilde{G}^e}_{\tilde{M}^e}(\phi^e,f^e).
\]
If $\phi^e$ and $M^e$ are locally relevant to $M$, Proposition 6.4 of \cite{STF1} allows us to define the linear form $I_M(\pi,X,f)$ by inversion of the formula 
\[
I_M(\phi^e,X,f)=\sum_{\pi\in\Pi(M,\zeta)}\Delta_M(\phi^e,\pi)I_M(\pi,X,f).
\]
The distribution $S^G_M(M^e,\phi^e,X,f)$ is the main objects appearing in the spectral side of the stable trace formula. 
In the case that  $M^e = M$, we have 
\[
S^G_M(\phi,X,f) = S_M^G(M,\phi,X,f).
\]
It is again stable and vanishes unless $M^e=M$ by the main Local Theorem 2 of \cite{STF1}.


We can now formulate the conjectural spectral transfer identity parallel to Conjecture \ref{pgeom}. 
Define the spectral analogue
\[
S_M(\phi',X,f) = \int_{\Phi_{2}(M)}\Theta_{\tilde\xi'}(\phi',\phi)S_M(\phi,X,f)d\phi,\qquad \phi'\in\Phi^\F_{2}(M,\zeta),
\]
and assume inductively that for any $M'\in\F_\el(M),$ $\psi'\in\Psi_{2}(\tilde{M}',\tilde\zeta')$, and $G'\in\F^0_{M'}(G)$, we have defined a linear form $\hat{P}^{\tilde{G}'}_{\tilde{M}'}(\psi')$ on $\PI(\tilde{G}',\tilde\zeta')$.  Then define
\be
\label{PMspec}
P^G_M(M',\psi',X,f) = S_M(\psi',X,f)  - \sum_{G'\in \F^0_{M'}(G)}\iota_{M'}(G,G')\hat{P}^{\tilde G'}_{\tilde M'}(\psi',f).
\ee
To complete the inductive definition, we would have to show in the special case of $M'=M$ that the distribution
\[
P^G_M(\psi,f) = P^G_M(M,\psi,f),\qquad \psi\in\Psi(M,\zeta)
\]
is primitive. Only then would we have a linear form $\hat{P}^{G}_{M}(\psi)$ on $P\I(G,\zeta)$ with 
\[
\hat{P}^{G}_{M}(\psi,f) = P^G_M(\psi,f) , \qquad f\in \C(G,\zeta),
\]
that is the analogue of $\hat{P}^{G'}_{M'}(\psi',f')$ for $(G,M)$. 

We then pose the following analogue of Conjecture \ref{pgeom}.

\begin{con}
\label{pspec}
$P^G_M(M',\psi',f)$ is primitive, and vanishes unless $M'=M$.
\end{con}

\noindent As we shall see later, these two conjectures will form the local basis for the primitisation of the trace formula.


\subsection{A stable weighted fundamental lemma}


We conclude this section with a specific form of the stable transfer that will be needed for the unramified terms in the geometric side of the trace formula, which plays the analogous role of the weighted fundamental lemma in the stable trace formula (or, what is more, the weighted transfer conjecture in the weighted stable trace formula \cite{wstf}.)

Let $F$ be a nonarchimedean local field, and assume that $G,Z$, and $\zeta$ are unramified over $F$. We write $\K_\reg(\bar{G})$ for the set of strongly regular conjugacy classes of $\bar{G}(F)=G(F)/Z(F)$ that are bounded, and $k\to \gamma(k)$ for the canonical injection from $\K_\reg(\bar{G})$ to $\Gamma_\reg(G,\zeta)=\Gamma_\reg(G_v,\zeta_v)$. We also write $\L_\reg(\bar{G})$ for the set of strongly regular stable conjugacy classes in $\bar{G}(F)$ that are bounded, and $\ell\to\delta(\ell)$ for the corresponding injection from $\L_\reg(\bar{G})$ to $\Delta_\reg(G,\zeta)=\Delta_\reg(G_v,\zeta_v)$. If $G'$ is any local endoscopic datum for $G$, there is a normalised transfer factor $\Delta_K(\delta',\gamma)$ attached to the hyperspecial maximal compact subgroup $K$ of $G(F)$ is a canonical function on $\Delta_{G\text{-reg}}(\tilde{G}',\tilde{\zeta}')\times \Gamma_\reg(G,\zeta)$. It depends on the choice of auxiliary data $(\tilde{G}',\tilde\xi')$ attached to $G'$. If $G'$ is unramified, there is a canonical class of admissible embeddings of $^LG'$ into $^LG$, so that we may set $\tilde{G}'=G'$. We set
\[
\Delta_K(\ell',k) = \Delta_K(\delta'(\ell'),\gamma(k)), \quad \ell'\in\L_{G\text{-reg}}(\bar{G}'), k \in \K_\reg(\bar{G})
\]
for the unramified endoscopic datum $G'$. It is independent of the character $\zeta$ and the choice of $\tilde\xi'$. We recall that the weighted fundamental lemma in the endoscopic setting asserts the existence of a function
$s^G_M(\ell), \ell \in \L_{G\text{-reg}}(M)$ such that for any $G$, $M$, and $K$, any unramified elliptic endoscopic datum $M^e$ for $M$, and any element $\ell^e\in \L_{G\text{-reg}}(M^e)$, the identity 
\[
\sum_{k \in \K_{G\text{-reg}}(M)}\Delta_{K\cap M}(\ell^e,k)r^G_M(k) = \sum_{G^e\in\E_{M^e}(G)}\iota_{M^e}(G,G^e)s^{G^e}_{M^e}(\ell^e).
\]
We refer to \cite[Conjecture 5.1]{STF1} for details. 

Recall that the stable transfer conjecture for orbital integrals \cite[Conjecture 5.1]{transfer} states that for every $f \in \C(G,\zeta)$, there exists an $f' = f^{G'}\in \SI(G',\zeta)$ such that
\[
f'(\delta') = \int_{\Delta(G/Z)} \Theta_{\tilde\xi'}(\delta',\delta)f^G(\delta) d\delta, \qquad \delta'\in\Delta_G(\tilde{G}')
\]
from $G$ to $G'$, where $f^G(\delta)$ denotes the stable orbital integral of $f$ at a strongly regular stable conjugacy class $\delta$. For applications to the trace formula, we shall  need a weighted version of this. It can be regarded as a primitive analogue of the weighted endoscopic transfer conjecture of \cite[Conjecture 3.3]{wstf} that  generalises the weighted fundamental lemma \cite[Conjecture 5.1]{STF1}. We now turn to the stable analogue, which we call the stable weighted fundamental lemma.
Set
\[
\Theta_{\tilde\xi'}(m',m) = \Theta_{\tilde\xi'}(\delta'(m'),\delta(m)), \quad m'\in\M_{G\text{-reg}}(\bar{G}'),\quad  m\in\M_{\reg}(\bar{G}),
\]
where $\M_{\reg}(G)$ the subset of primitive elements in $\L_{\text{reg}}(G)$, namely those whose image in $\Delta(G,\zeta)$ is contained in $P(G,\zeta)$. Similarly we write  $\M_G(M)$ for the subset of primitive elements in $\L_{G\text{-reg}}(M)$.

\begin{con}\label{conjfl}
Let $F$ be a nonarchimedean local field over which $G$ is unramified. For each $G$ and $M$, there is a function 
$
p^G_M(m),$ on  $\M_{G}(M), 
$
such that for any unramified mesoscopic datum $M'\in \F(M)$, and $m'\in \M_{G}(M')$, the transfer
\[
s^G_M(m') = \int_{\M_{G}(M)} \Theta_{\tilde\xi'}(m',m)s^G_M(m) dm
\]
equals
\[
\sum_{G'\in \F_{M'}(G)}\iota_{M'}(G,G')p^{\tilde G'}_{\tilde M'}(m').
\]
\end{con}

\noindent The function $p^G_M(m)$ is uniquely determined by the required identity, for if $M' = M$, then $G \in \F_{M'}(G)$ and the required identity can be written as 
\[
p^G_M(m) = \int_{\M_{G}(M)} \Theta_{\tilde\xi'}(m',m)s^G_M(m) dm - \sum_{G'\neq G}\iota_{M'}(G,G')p^{\tilde G'}_{\tilde M'}(m'),
\]
which serves as an inductive definition for $p^G_M$. The conjecture then amounts to proving the identity for $M'\neq M$. Moreover, in the case $M=G$, this specializes to the stable transfer conjecture \cite[Conjecture 5.1]{transfer}, and in particular is known whenever the refined local Langlands conjecture is known.

Finally, though we do not need it here, we note that it is also possible to formulate the stable weighted fundamental lemma for the Hecke algebra, governed by the mapping of spherical Hecke algebras  $\H({G}',K') \to \H(G,K)$ induced by $\xi'$ via the Satake isomorphism.

\section{Unramified geometric terms}
\label{urg}

\subsection{Transition to global trace formula}\label{global}

We are now ready to turn to the global setting. To do so, we need to globalise certain spaces that we have been working with. The general procedure follows that of \cite{STF1} and \cite{wstf}.
Let $F$ be a number field. Fix a finite set of places $V$ containing the ramified places $V_\text{ram}(G,\zeta)$ of $G$ and $\zeta$, and such that $V$ contains all archimedean valuations of $F$. We shall consider the sets $\Delta(G_V^Z,\zeta_V)$ analogous to the local spaces $\Delta(G,\zeta)$ from earlier, and similarly for other sets. 

On the geometric side, we have to construct certain `elliptic' subsets of $P^\F(G^Z_V,\zeta_V)$ and $P(G^Z_V,\zeta_V)$, which we shall do inductively and using the subset $\Delta(G,V,\zeta)$ of $\Delta(G^Z_V,\zeta_V)$. Define first the set $P^\F_\el(G,V,\zeta)$ to be the set of $\rho\in P^\F(G^Z_V,\zeta_V)$ such that either $\Theta_{\tilde\xi'}(\delta,\rho)\neq 0$ for some $\delta\in \Delta_\el(G,V,\zeta)$, or $\rho$ is the image in $P^\F(G^Z_V,\zeta_V)$ of an element $\rho'$ in the subset $P_\el(\tilde G',V,\tilde\zeta')$ of $P((\tilde G'_V)^{\tilde Z '},\tilde\zeta_V')$ for some $G' \in \F_\el^0(G,V)$. Here we have also defined inductively
\[
P_\el(G,V,\zeta) = P^\F_\el(G,V,\zeta)\cap P(G^Z_V,\zeta_V).
\]
We then define 
\[
P(G,V,\zeta) = \{ \mu^G \in P\D(G_V^Z,\zeta_V) : \mu \in P_\el(M,V,\zeta), M\in \L\},
\]
where $\mu^G$ is the $\zeta_V$-equivariant distribution on $G_V^Z$ induced by $\mu$, and similarly for $P^\F(G,V,\zeta)$. These will describe the domain of our primitive global geometric coefficients.

On the spectral side, we similarly construct discrete subsets of $\Psi^\F(G_V^Z,\zeta_V)$ and $\Psi(G_V^Z,\zeta_V)$, which we shall do inductively and using the subset $\Phi(G,V,\zeta)$ of $\Phi(G_V^Z,\zeta_V)$. Define first the set $\Psi^\F_\disc(G,V,\zeta)$ to be the set of $\psi\in \Psi^\F(G_V^Z,\zeta_V)$ such that either $\Theta_{\tilde\xi'}(\phi,\psi)\neq 0$ for some $\dot\phi\in \Phi(G,V,\zeta)$, or $\psi$ is the image of an element $\psi'$ in the subset $\Psi_\disc(\tilde G',V,\tilde\zeta')$ of $\Psi((\tilde G'_V)^{\tilde Z '},\tilde\zeta_V')$ for some $G' \in \F_\el^0(G,V)$. Here we have also defined inductively
\[
\Psi_\el(G,V,\zeta) = \Psi^\F_\el(G,V,\zeta)\cap P(G^Z_V,\zeta_V).
\]
We then define 
\[
\Psi(G,V,\zeta) = \{ \nu^G \in P\F(G_V^Z,\zeta_V) : \nu \in \Psi_\el(M,V,\zeta), M\in \L\},
\]
where now $\nu^G$ is the $\zeta_V$-equivariant distribution on $G_V^Z$ induced by $\nu$, and similarly for $\Psi^\F(G,V,\zeta)$. These will describe the domain of our primitive global spectral coefficients. The set $\Phi(G,V,\zeta)$ has a natural Borel measure given by
\[
\int_{\Phi(G,V,\zeta)} h(\phi)d\phi = \sum_{M\in \L}|W^M_0||W^G_0|^{-1}\sum_{\chi\in\Phi_\disc(M,V,\zeta)}\int_{i\a^*_{M,Z}}h(\chi_\lambda^G)d\chi,
\]
where $h$ is a compactly supported function on $\Phi(G,V,\zeta)$. This induces a measure on the subset $\Psi(G,V,\zeta)$, hence
\[
\int_{\Psi(G,V,\zeta)} h(\psi)d\psi = \sum_{M\in \L}|W^M_0||W^G_0|^{-1}\sum_{\chi\in\Psi_\disc(M,V,\zeta)}\int_{i\a^*_{M,Z}}h(\chi_\lambda^G)d\chi.
\]

The stable transfer factors are defined by simply taking the product of their local analogues,
\[
\Theta_{\tilde\xi'}(\delta',\delta) = \prod_{v\in V}\Theta_{\tilde\xi'}(\delta'_v,\delta_v),\qquad \delta' \in \Delta^\F(G_V^Z,\zeta_V), \quad \delta\in \Delta(G_V^Z,\zeta_V)
\]
and 
\[
\Theta_{\tilde\xi'}(\phi',\phi) = \prod_{v\in V}\Theta_{\tilde\xi'}(\phi'_v,\phi_v),\qquad \phi' \in \Phi^\F(G_V^Z,\zeta_V),\quad \phi\in \Phi(G_V^Z,\zeta_V),
\]
defined with respect to the set $\F(G_V)$ of products $G_V'$ of local mesoscopic data $G'_v\in \F(G_v)$, along with the corresponding local auxiliary data $(\tilde G'_v,\tilde\xi'_v)$. The adjoint transfer factors can also be defined in the same way. The domain of integration will be taken over $\Delta(\bar G_V^Z,\zeta_V)$, where we recall that $G^Z_V/ Z_V = \tilde G^Z_V/ \tilde Z_V$.

We also define our global coefficient $\iota(G,G')$. Given $G'\in \F(G)$, we define $S_{\xi'} = Z(\xi'(\G'))$ and $\bar{S}_{\xi'} = S_{\xi'}/Z(\hat{G})^\Gamma$. Then $|\bar{S}_{\xi'}|$ is finite if and only if $G'$ is elliptic. Following \cite[\S2]{problems}, we would like a decomposition of the global stable trace formula
\[
S^{G}(f) = \sum_{G' \in \F_\el(G)}\iota(G,G') \hat{P}^{\tilde{G}'}(f') 
\]
for appropriate coefficients $\iota(G,G')$. 
In the case of endoscopy, the analogous coefficient is given by
\[
\iota(G,G^e)= |\text{Out}_G(G^e)|^{-1} |Z(\hat G^e)^\Gamma/Z(\hat G)^\Gamma|^{-1}|\ker^1(F,Z(\hat G^e)||\ker^1(F,Z(\hat G)|^{-1},
\] 
where Out$_G(G^e) = \text{Aut}_G(G^e)/\hat{G}$ and $\ker^1(F,Z(\hat G^e)$ is the subgroup of locally trivial elements in $H^1(F,Z(\hat{G}))$.
On other hand, the work of Mok \cite{Mok} that gives a weak primitisation of the (spectral side) of the trace formula for odd orthogonal groups suggests that $\iota(G,G')$ should be related to the global stable multiplicity formula. Motivated by this, we set
\be
\label{iota}
\iota(G,G') = |\text{Out}_G(G')|^{-1}|\bar{S}_{\xi'}|^{-1} = |\text{Out}_G(G')|^{-1}|Z(\xi'(\G'))/Z(\hat{G})^\Gamma|^{-1}.
\ee
In particular it depends only on the data $G$ and $G'$.



\subsection{Global geometric coefficients}

We now consider the geometric side of the stable trace formula. Recall that the weighted stable trace formula \cite{wstf} takes the form
\[
 \sum_{M\in\L}|W^M_0||W^G_0|^{-1}\sum_{\delta\in\Delta(M,V,\zeta)}b^{M}_{r,s}(\delta)S_M(\delta,f).
\]
The stable geometric coefficients $b^M_{r,s}$  are defined inductively by the formula
\[
a^{G}_{r,s}(\gamma) = \sum_{G^e}\sum_{\delta^e}\iota(G,G^e)b^{\tilde{G}^e}_{r,s}(\delta^e)\Delta_G(\delta^e,\gamma),
\]
with $G^e,\delta^e,$ and $\delta$ summed over $\E_\el(G,V)$ and $\Delta((\tilde{G}^e_V)^{\tilde{Z}^e},\tilde{\zeta}^e_V)$ respectively. By \cite[Theorem 4.3(b)]{wstf}, the coefficients $b^M_{r,s}$ are supported as distributions on the discrete subset $\Delta(M,V,\zeta)$. Correspondingly, we define primitive geometric coefficients inductively by the formula
\be
\label{cgdef}
b^{G}_{r,s}(\delta) = \sum_{G'}\sum_{\rho' \in P((\tilde G'_V)^{\tilde Z'},\tilde\zeta'_V)}\iota(G,G')c^{\tilde{G}'}_{r,s}(\rho')\Theta_{\tilde \xi'}(\rho',\delta),
\ee
where the outer sum is now taken over the set $\F_\el(G,V)$ of global elliptic mesoscopic datum of $G$ that are unramified away from $V$. We also fix a large finite set of places $S$ containing $V$, that depends on the support of $f$ \cite[\S4]{witf}. 

We now make a minor simplification in comparison to \cite{wstf}. We shall take our global test function to be of the form
\be
\label{testf}
f \times u^V_S \times b^S = f \times \prod_{v\in S-V} u_v \times \prod_{v\not\in S} b_v, \qquad f\in \H(G,V,\zeta)
\ee
where $u_v$ is the unit element of the $\zeta^{-1}$-equivariant Hecke algebra of $G_v$, and $b_v = (b^r_s)_v$ is the basic function at $v$. We are assuming that the representation $r$ and $s\in\CC$ to be fixed with Re$(s)$ large enough. In \cite{wstf}, the test function $f\times b^V$ was used instead of \eqref{testf}, with $f$ belonging to a larger space $\C^\circ(G,V,\zeta)$. The further restriction here to $\H(G,V,\zeta)$ is a matter of convenience, as the non-compactness needed for our purposes in the trace formula is precisely to allow for the basic functions $b_v$ to be used as inputs.

Given any admissible elements $\dot\gamma_S\in\Gamma_\el^\E(G,S,\zeta)$ and $\dot\delta_S\in\Delta^\E_\el(G,S,\zeta)$, we recall the elliptic variants $b^G_{r,s,\el}(\dot\delta_S)$ defined inductively by
\[
a^{G}_{r,s,\el}(\dot\gamma_S) = \sum_{G^e}\sum_{\dot\delta_S^e}\iota(G,G^e)b^{\tilde{G}^e}_{r,s,\el}(\dot\delta_S^e)\Delta_G(\dot\delta_S^e,\dot\gamma_S)
\]
and
\[
b^G_{r,s,\el}(\delta,S) = \sum_{\ell\in\L_\el^V(\bar{G},S)}b^G_{r,s,\el}(\delta\times \ell)r_G(\ell)
\]
for $\delta\in\Delta^\E_\el(G,V,\zeta)$, and where the function $r_G(\ell)$ is the product of unramified orbital integrals at the unit element of the $\zeta^{-1}$-equivariant Hecke algebra $\H(G_v,\zeta_v)$ at $\ell$. We note that this is a slight simplification from the definition given in \cite{witf}, so that we may use the weighted fundamental lemma instead of the more general weighted transfer conjecture posed in \cite{wstf}. Correspondingly, we define primitive elliptic geometric coefficients inductively by the formula
\[
b^{G}_{r,s,\el}(\delta) = \sum_{G'\in \F_\el(G,V)}\iota(G,G')\sum_{\rho'}c^{\tilde{G}'}_{r,s,\el}(\rho')\Theta_{\tilde \xi'}(\rho',\delta)
\]
and
\[
c^G_{r,s,\el}(\rho,S) = \sum_{m\in\M_\el^V(\bar{G},S)}c^G_{r,s,\el}(\rho\times m)s_G(m)
\]
where $s_G(m)$ is the stabilised form of $r_G(m)$ given by the weighted fundamental lemma. Finally, we define also the coefficient
\be
\label{cSdot}
b^{G}_{r,s,\el}(\dot\delta_S) = \sum_{G'\in \F_\el(G,S)}\iota(G,G')\sum_{\dot\rho'_S}c^{\tilde{G}'}_{r,s,\el}(\dot\rho'_S)\Theta_{\tilde \xi'}(\dot\rho'_S,\dot\delta_S).
\ee
where $\dot\rho'_S$ runs over $P_\el(\tilde G',S,\tilde\zeta')$. Just as with $b^M_{r,s}$, the supports of these variant distributions are also discrete.

\subsection{The elliptic and orbital parts}

Recall next the elliptic and orbital parts of the stable trace formula,
\be
\label{sell}
S^G_{r,s,\el}(\dot{f}_S) = \sum_{\dot\delta_S\in\Delta_\el(G,S,\zeta)}b^{G}_{r,s,\el}(\dot\delta_S)\dot{f}_{S,G}^{\E}(\dot\delta_S)
\ee
and
\be
\label{sorb}
S^G_{r,s,\orb}(f) = \sum_{\delta\in\Delta(G,V,\zeta)}b^{G}_{r,s}(\delta)f_{G}^\E(\delta).
\ee
Here the transfer
$
f\to f^\E_G(\delta) = f^e(\delta^e)
$
is a linear form on $\H(G_V,\zeta_V)$ for any $\delta^e\in\Delta_{G\text{-reg}}(\tilde{G}^e_V,\tilde\zeta^e_V)$ with image $\delta\in\Delta_\reg^\E(G_V,\zeta_V)$. Let $\I^\E(G_V,\zeta_V)$ and $\I(G_V,\zeta_V)$ be the spaces spanned by $f_G$ and $f^\E_G$ respectively for any $f\in \H(G_V,\zeta_V)$. The map $f_G\to f_G^\E$ provides an isomorphism between these two spaces. We also denote $\SI(G_V,\zeta_V)$ the space spanned by $f^G$. We note that whereas the weighted stable trace formula has been established for a larger class of noncompactly suppported $f$, for our intended application it will suffice to restrict to $\H(G_V,\zeta_V)$ for convenience, as shown in \cite{wstf} it is not difficult to extend the class of valid test functions. 

Define inductively  the distributions
\[
S^G_{r,s,\el}(f)= \sum_{G' \in \F_\el(G,V)}\iota(G,G')\hat{P}^{\tilde{G}'}_{r,s,\el}(f') 
\]
and
\[
S^G_{r,s,\orb}(f)= \sum_{G' \in \F_\el(G,V)}\iota(G,G')\hat{P}^{\tilde{G}'}_{r,s,\orb}(f').
\]
We then define the mapping $f\to f^\F_G = f'(\delta')$ as a linear form on $\H(G_V,\zeta_V)$ now for any $\delta'\in\Delta_{G\text{-reg}}(\tilde{G}'_V,\tilde\zeta'_V)$ with image $\delta\in\Delta_\reg^\F(G_V,\zeta_V)$. Assuming the local Langlands correspondence, by Theorem 6.1 
and Lemma 6.2 of \cite{transfer}, this induces an isomorphism between $\SI(G_V,\zeta_V)$ and $\SI^\F(G_V,\zeta_V)$. Also, we denote by $\H_\adm(G,S,\zeta)$ the subspace of functions in $\H(G,S,\zeta)$ whose support is an admissible subset of $G_S$ in the sense of \cite[\S1]{STF1}.

\begin{lem} 
\label{geomlemc}
Let $\dot f_S \in \H_\adm(G,S,\zeta)$ and $f\in 	\H(G,V,\zeta)$. Then we have
\be
\label{pelllem}
P^G_{r,s,\el}(\dot{f}_S) = \sum_{\dot\rho_S\in P_\el^\F(G,S,\zeta)}c^{G}_{r,s,\el}(\dot\rho_S)\dot{f}_{S,G}^{\F}(\dot\rho_S).
\ee
If $P^G_{r,s,\el}(\dot{f}_S)$ is primitive, then $c_{r,s,\el}(\dot\rho_S)$ is supported on $P_\el(G,S,\zeta)$. Also,
\be
\label{porblem}
P^G_{r,s,\orb}(f) = \sum_{\rho \in P^\F(G,V,\zeta)}c^{G}_{r,s}(\rho)f_{G}^\F(\rho).
\ee
If $P^G_{r,s,\orb}(f)$ is primitive, then $c_{r,s}(\rho)$ is supported on $P(G,V,\zeta)$.
\end{lem}

\begin{proof}
We shall derive the second expansion, and the first will follow in the same manner. Assume inductively that the required expansions hold when $G$ is replaced with any proper mesoscopic datum $\tilde G'$. Moreover, we assume that $\hat{P}_{r,s,\orb}^{\tilde G}$ comes from a primitive distribution on a quasisplit inner $K$-form of $\tilde G'$, from which it follows that $c_{r,s}^{\tilde G'}$ is supported on $P(\tilde G',V,\tilde\zeta')$, giving
\[
\hat{P}_{r,s,\orb}^{\tilde G}(f') = \sum_{\rho' \in P(\tilde G',V,\tilde\zeta')}c_{r,s}^{\tilde G'}(\delta')f'(\rho').
\]
Now then writing
\[
S^G_{r,s,\orb}(f) - P^G_{r,s,\orb}(f) = \sum_{G' \in \F^0_\el(G,V)}\iota(G,G')\hat{P}^{\tilde{G}'}_{r,s,\orb}(f'),
\]
where $\F^0_\el(G,V) = \F_\el(G,V) - \{G\}$, we see that the righthand side equals 
\[
\sum_{G' \in \F^0_\el(G,V)}\iota(G,G')\sum_{\rho' \in P(\tilde G',V,\tilde\zeta')}c_{r,s}^{\tilde G'}(\rho')f'(\rho').
\]
Applying the stable geometric transfer followed by our inductive definition, 
\begin{align*}
&\sum_{G' \in \F_\el^0(G,V)}\iota(G,G')\sum_{\rho' \in P(\tilde G',V,\tilde\zeta')}c_{r,s}^{\tilde G'}(\rho')\int_{\Delta(G/Z)}\Theta_{\tilde\xi'}(\rho',\delta)f(\delta)d\delta\\
& = \int_{\Delta(G/Z)} \left(b^{G}_{r,s}(\delta) - \sum_{\rho} c_{r,s}^{G}(\delta)\Theta_{\tilde\xi}(\rho,\delta)\right) f(\delta)d\delta\\
& = \int_{\Delta(G/Z)} b^{G}_{r,s}(\delta)f(\delta)d\delta - \sum_{\rho} c_{r,s}^{G}(\delta) f^\F(\delta),
\end{align*}
where the interchanging the sums and integrals is justified by the absolute convergence of the trace formula and \cite[Lemma 4.3(iii)]{transfer}. Moreover, by \cite[Theorem 4.3(b)]{wstf} we know that the coefficient $b^{G}_{r,s}$, viewed as a distribution, is supported on the discrete subset $\Delta(G,V,\zeta)$. Then by the formula \eqref{sorb}, the desired expression follows.

Finally, by varying the test functions $\dot f_S$ and $f$ respectively, the support conditions of $c^G_{r,s}$ and $c^G_{r,s,\el}$ follow.
\end{proof}

Now define inductively linear forms $\hat{P}^{\tilde G'}_{r,s}$ on $P\I(\tilde G',V,\tilde\zeta')$ by the relation
\[
S^G_{r,s}(f) = \sum_{G' \in \F_\el^0(G,V)}\iota(G,G')\hat{P}^{\tilde G'}_{r,s}(f')  + P^G_{r,s}(f),
\]
and the inductive assumption that if $G$ is replaced by $G'\in \F_\el^0(G,V)$ then the analogue of $P^G_{r,s}$ is defined and primitive.

\begin{lem}
\label{orbgeom}
The difference $P^G_{r,s}(f) -P^G_{r,s,\orb}(f)$ is equal to
\[
\sum_{M\in\L^0}|W^M_0||W^G_0|^{-1}\sum_{M'\in\F_\el(M,V)}\iota(M,M')\sum_{\rho'\in P(\tilde M',V,\tilde\zeta')}c^{\tilde M'}_{r,s}(\delta')P^G_M(M',\rho',f).
\]
If $P^G_M(M',\rho',f)$ is vanishes for $M'\neq M$, then this simplifies to
\begin{align*}
\sum_{M\in\L^0}|W^M_0||W^G_0|^{-1}\sum_{\rho\in P(M,V,\zeta)}c^{M}_{r,s}(\rho)P^G_M(\rho,f).
\end{align*}
\end{lem}

\begin{rem}
\label{comp}
The vanishing condition on $P^G_M(M',\rho',f)$ is somewhat stronger than Conjecture \ref{pgeom}. Namely the conjecture is stated for the local linear form $P^G_M$ on $\PI(G,\zeta)$, but in the above we require the same but for the compound linear form on $\PI(G_V^Z,\zeta_V)$ (Moeglin and Waldspurger call these semi-global). But by the use of appropriate splitting formulas, which we shall prove in a later paper, the conjecture for the compound linear forms reduces to that for the local linear forms. The same will be true on the spectral side in Lemma \ref{unitspec}.
\end{rem}

\begin{proof}
Consider the difference 
\begin{align*}
&(S^G_{r,s}(f) - S^G_{r,s,\orb}(f)) - (P^G_{r,s}(f) - P^G_{r,s,\orb}(f))\\
&=\sum_{G' \in \F_\el^0(G,V)}\iota(G,G')(\hat{P}^{\tilde G'}(f') - \hat{P}^{\tilde G'}_\orb(f')).
\end{align*}
Assume inductively that the required formula holds for any $G' \in \F^0_\el(G,V)$, so that we can write the latter as 
\[
\sum_{G' \in \F_\el^0(G,V)}\iota(G,G') \sum_{R' \in (\L')^0}|W^{R'}_0||W^{G'}_0|^{-1}\sum_{\rho'\in P(\tilde R',V,\tilde\zeta')}c^{\tilde R'}(\rho')\hat{P}^{\tilde G'}_{\tilde R'}(\rho',f').
\]
We claim that this is equal to
\[
 \sum_{R \in \L^0}|W^{R}_0||W^{G}_0|^{-1} \sum_{R' \in \F_\el(R)}\iota(R,R')\sum_{\rho'\in P(\tilde R',V,\tilde\zeta')}c^{\tilde R'}(\rho')P_{R'}(\rho',f),
\]
where 
\[
P_{R'}(\rho',f) = \sum_{G'\in \F_{R'}^0(G)}\iota_{R'}(G,G')\hat{P}^{\tilde G'}_{\tilde R'}(\rho',f'),
\]
by adapting the counting argument of \cite[Lemma 10.2]{STF1} and \cite[Lemma 9.2]{ArtTW}, where the difference now is that the identity
\[
|\out_G(G')|\iota(G,G') = |\out_R(R')|\iota(R,R')\iota_{R'}(G,G')
\]
follows instead from our definitions of the coefficients \ref{iota} and \eqref{iotam}, also noting that Aut$_G(G')$ is given by the set of $g\in \hat{G}$ such that $g\xi'(\G')g^{-1} = \xi'(\G')$. Then, we also write $P_{R'}(\rho',f)$ as
\[
\sum_{G'\in \F_{R'}^0(G)}\iota_{R'}(G,G')\hat{P}^{\tilde G'}_{\tilde R'}(\rho',f')= S_R(\rho',f) - P^G_R(\rho',f)
\]
by the inductive definition.

Finally, using the definition \eqref{cgdef} and expanding $S_R(\rho',f)$, we see that it is equals the difference 
\[
 \sum_{M\in\L^0}|W^M_0||W^G_0|^{-1}\left(\sum_{\delta\in\Delta(M,V,\zeta)} b^M(\delta)S^G_M(\delta,f) - \sum_{\rho\in P(M,V,\zeta)}c^{M}_{r,s}(\rho)P^G_M(\rho,f)\right).
\]
But of course the first sum in parentheses gives $S^G_{r,s}(f) - S^G_{r,s,\orb}(f)$, so it follows that the second sum gives $P^G_{r,s}(f) - P^G_{r,s,\orb}(f)$, which is what we want.
\end{proof}

\subsection{Primitisation of the unramified terms}

We now want to apply the stable weighted fundamental lemma. Inductively define the function
\[
p^G_M(m) = s^G_M(m) - \sum_{G'\in \F_{M}(G)}\iota_{M}(G,G')p^{\tilde G'}_{\tilde M}( m'). 
\]
if $V$ contains $V_\ram(G)$, and zero otherwise. Also define $\M^\F(\bar G^V_S)$ similarly as the set of `bounded elements' of $P^\F(G^V_S,\zeta^V_S)$, given by the quotient of $G$-relevant pairs $(G', m')$ with $G'\in \F(G^V_S)$ and $ m'\in \M((\bar{G}')^V_S)$, where we recall that $\bar {\tilde{ G}}' = \bar G'$. 

\begin{lem}
\label{FLV}
Let $ m\in \M(\bar M^V_S)$. Then for any $M' \in \F_\el(M)$ and any $ m' \in \M((\bar M')^V_S)$ with image $ m\in \M^\F(\bar M^V_S)$, we have
\[
s^G_M( m) = \sum_{G'\in \F_{M'}(G)}\iota_{M'}(G,G')p^{\tilde G'}_{\tilde M'}( m').
\]
\end{lem}

\begin{proof}
First suppose that $V$ does not contain all the ramified places of $M'$, but that $S$ is large enough that it does, so that $M'$ ramifies in some $v\in S-V$. In this case $p^{\tilde G'}_{\tilde M'}( m')$ vanishes for all $G'\in \F_{M'}(G)$, and we have to show that $s^G_M( m)$ does also.  Suppose $S-V$ is a union of two disjoint nonempty sets $V_1$ and $V_2$. Then we may write
\[
 m' =  m'_1\times m'_2, \quad  m_i' \in \M(\bar M'_{V_i}),\qquad  m =  m_1\times m_2, \quad  m_i \in \M(\bar M_{V_i})
\]
where $ m_i$ is the image of $ m'_i$ in $\M^\F(\bar M_{V_i})$. Now we know that the weighted orbital integral $r^G_M( m,f)$ satisfies a splitting formula, it follows then that its stable counterpart does also by a variant of \cite[Theorem 6.1]{ArtTW}, hence
\[
s^G_M( m)  = \sum_{L_1,L_2\in \M(M)}e^G_M(L_1,L_2)s^{L_1}_M( m_1)s^{L_2}_M( m_2),
\]
reducing to the case where $S-V$ is singleton, say $S-V=\{v\}$. Applying further the stable germ expansion for $s^G_M( m)$, we may reduce to the case that $ m$ is $G$-regular (see for example \cite[Appendix C]{wstf} or \cite{MW1}). Then if $M'$ is ramified at $v$, it vanishes by \cite[Proposition 8.1]{STF1}, whereas if $M'$ is unramified at $v$, we may apply the stable weighted fundamental lemma (Conjecture \ref{conjfl}).
\end{proof}

Recall also the elliptic variant 
\[
S_{r,s,\el}(f,S) = \sum_{\delta\in \Delta^\E(G,V,\zeta)}b^G_{r,s,\el}(\rho,S)f^\E_G(\delta),
\]
and define inductively another family of linear forms $\hat{P}^{\tilde G'}_{r,s,\el}$ on $P\I(\tilde G',V,\tilde\zeta')$ by
\[
S_{r,s,\el}(f,S) = \sum_{G'\in \F_\el(G,V)}\iota(G,G') \hat{P}^{\tilde G'}_{r,s,\el} (f',S).
\]
We then have the following application in the special case of $M=G$.

\begin{cor}
\label{FLcor}
Let $S$ be large enough such that $\dot f_S = f\times u^V_S$ belongs to $\H^\adm(G,S,\zeta)$.  Then 
\[
P^G_{r,s,\el}(f,S) = \sum_{\rho\in P^\F_\el(G,V,\zeta)} c^G_{r,s,\el}(\rho,S)f^\F_G(\rho).
\]
\end{cor}

\begin{proof}
Let $u^{V,G}_S$ be the image of the unit element in $S\I(G^V_S,\zeta^V_S)$. Applying Lemma \ref{FLV} in the case $M=G$, we see that the map $f\to \dot f_S = f\times u^V_S$ commutes with transfer. That is, we have
$
\dot f_S' = f' \times (u^V_S)',
$
and hence $\dot f'_S$ vanishes unless $G'\in \F_\el(G,V)$. It then follows inductively from this and \eqref{sell} that $P^G_{r,s,\el}(f,S) = P^G_{r,s,\el}(\dot f_S)$. Then by \eqref{pelllem} we obtain the desired formula.
\end{proof}

We can now put this together to prove the following reduction. Let $\L^V_\el(\bar M,S)$ is the intersection of $\L(\bar M^V_S)$ with the set of $\ell\in\L^\F(G^V_S)$ such that $\delta\times \ell$ belongs to $\Delta^\E_\ell(G,S,\zeta)$ for some $\delta\in\Delta^\E(G^Z_V,\zeta_V)$. Similarly, we define $\M^V_\el(\bar M,S)$ to be the intersection of $\M(\bar M^V_S)$ with the set of $m\in\M^\F(G^V_S)$ such that $\rho\times m$ belongs to $P^\F_\el(G,S,\zeta)$ for some $\rho\in P^\F(G^Z_V,\zeta_V)$.

\begin{thm}
\label{geomprop}
Let $S\supset V$ be a large finite set of valuations. Then for any $\rho\in P^\F(G,V,\zeta)$, we have
\be
\label{cgelldiff}
c^G_{r,s}(\rho) - c^G_{r,s,\el}(\rho,S) =  \sum_{M\in\L^0}|W^M_0||W^G_0|^{-1}\sum_{m \in \M_\el^V(\bar M,S)} c^M_{r,s,\el}(\rho_M\times m)p^G_M(m)
\ee
if $\rho\in P(G,V,\zeta)$, and vanishes if it lies in its complement.
\end{thm}

\begin{proof}
Consider 
\[
S^G_{r,s,\orb}(f) - S^G_{r,s,\el}(f,S) = \sum_{\delta\in \Delta^\E(G,V,\zeta)}(b^G_{r,s,}(\delta) - b^G_{r,s,\el}(\delta,S))f^\E_G(\delta).
\]
By \cite[Theorem 4.5(b)]{wstf}, it equals 
\be
\label{SG0}
S^{G,0}_{r,s,\orb}(f,S) =  \sum_{M\in\L^0}|W^M_0||W^G_0|^{-1}\sum_{\dot\delta_S} b^{M}_\el(\dot\delta_S)s^G_M(\dot\delta_S,f),
\ee
where $\dot\delta_S=\delta\times\ell$ runs over the product of $\Delta_\el(M,V,\zeta)$ with $\L^V_\el(\bar M,S)$, and $s^G_M(\dot \delta_S,f) = s^G_M(\ell)f^M(\delta)$. 

Also, by \eqref{porblem} and Corollary \ref{FLcor}, consider 
\[
P^G_{r,s,\orb}(f) - P^G_{r,s,\el}(f,S) = \sum_{\rho\in P^\F(G,V,\zeta)}(c^G_{r,s}(\rho) - c^G_{r,s,\el}(\rho,S))f^\F_G(\delta).
\]
If we substitute \eqref{cgelldiff} into the righthand side, then the proposition is equivalent to showing that the latter difference is equal to
\[
P^{G,0}_{r,s,\orb}(f,S) =  \sum_{M\in\L^0}|W^M_0||W^G_0|^{-1}\sum_{\dot\rho_S}c^M_{r,s,\el}(\dot\rho_S)p^G_M(\dot\rho_S,f),
\]
where now $\dot\rho_S=\rho\times m$ runs over the product of $P_\el(M,V,\zeta)$ with $\M^V_\el(\bar M,S)$, and 
\[
p^G_M(\dot \rho_S,f) = p^G_M(m)f^M(\rho).
\]

Now we again consider the difference
\begin{align}
&(S^G_{r,s,\orb}(f) - S^G_{r,s,\el}(f,S)) - (P^G_{r,s,\orb}(f) - P^G_{r,s,\el}(f,S)) \label{sorbel}\\
&= \sum_{G'\in \F^0_\el(G,V)}\iota(G,G')(\hat{P}^{\tilde G'}_{r,s,\orb}(f') - \hat{P}^{\tilde G'}_{r,s,\el}(f',S)).\notag
\end{align}
Assuming inductively that 
\[
\hat{P}^{\tilde G'}_{r,s,\orb}(f') - \hat{P}^{\tilde G'}_{r,s,\el}(f',S) = \hat{P}^{\tilde G',0}_{r,s,\orb}(f',S)
\]
for any $G'\in \F^0_\el(G,V)$ and again using the same rearrangement as in the proof of Lemma \ref{orbgeom}, the last expression can be written as
\[
\sum_{R\in (\L)^0}|W^R_0||W^{G}_0|^{-1}\sum_{R'\in \F_\el(R,V)}\iota(R,R')\sum_{\dot\rho_S}c^{\tilde R'}_\el(\dot\rho_S')\sum_{G'\in \F^0_{R'}(G)}\iota_{R'}(G,G')\hat{p}^{\tilde G'}_{\tilde R'}(\dot\rho_S',f'),
\] 
where $\dot\rho_S'$ runs over the product of $P_\el(\tilde R',V,\tilde\zeta')$ and $\M^V_\el(\tilde R',S)$. We write the inner sum as 
\[
\sum_{G'\in \F_{R'}(G)}\iota_{R'}(G,G')\hat{p}^{\tilde G'}_{\tilde R'}(\dot\rho_S',f') - p^G_R(R',\dot\rho_S',f),
\]
where we define $p^G_R(R',\dot\rho_S',f)$ to be $p^G_R(\dot\rho_S,f)$ if $R' =R$ and $\dot\sigma_S'=\dot\sigma_S$, and 0 otherwise. The contribution of the second term $ p^G_R(R',\dot\rho_S',f)$ to \eqref{sorbel} is equal to $P^{G,0}_{r,s,\orb}(f,S)$. The first term on the other hand, gives
\[
\sum_{G'\in \F_{R'}(G)}\iota_{R'}(G,G')\hat{p}^{\tilde G'}_{\tilde R'}(m')f^{R'}(\rho'),
\]
then by taking $R = M$ and  Lemma \ref{FLV} we can write the latter as
\[
s^G_M(m)f^{M'}(\rho') = s^G_M(m)f^{\F}(\rho)= s^G_M(\dot\rho_S',f),
\]
where $\rho\times m$ is the image of $\rho'\times m'$ in the product of $P^\F_\el(M,V,\zeta)$ with $\M^{V,\F}(\bar M,S)$. It follows then that its contribution to \eqref{sorbel} is
\be
\label{sorbel1}
\sum_{M\in (\L)^0}|W^M_0||W^{G}_0|^{-1}\sum_{M'\in \F_\el(M,V)}\iota(M,M')\sum_{\dot\rho_S}c^{\tilde M'}_{r,s,\el}(\dot\rho_S') s^G_M(\dot\rho_S',f),
\ee
where now $\dot\rho_S'$ runs over the product of $P_\el(\tilde M',V,\tilde\zeta')$ and $\M^V_\el(\tilde M',S)$ instead. 

By Lemma \ref{FLV}, we may extend the sum over $M'$ over the larger set $\F_\el(M,S)$ since $s^G_M(\ell)$ vanishes in the complement of $\F_\el(M,V)$. Also, it follows from the definitions that
\[
s^G_M(\dot\rho_S',f) = \int_{\Delta(G_S/Z_S)}\Theta_{\tilde \xi'}(\dot\rho'_S,\dot\delta_S) s^G_M(\dot\delta_S,f)d\dot\delta_S.
\]
Then applying the definition \eqref{cSdot}, it follows that the sum over $M'$ \eqref{sorbel1} can be expressed as
\[
\sum_{M'\in \F_\el(M,S)}\iota(M,M')\sum_{\dot\rho_S}c^{\tilde M'}_{r,s,\el}(\dot\rho_S') \int_{\Delta(G_S/Z_S)}\Theta_{\tilde \xi'}(\dot\rho'_S,\dot\delta_S) s^G_M(\dot\delta_S,f)d\dot\delta_S,
\]
and interchanging the integral with the sums, we have again by the support of the distributions $b^{M}_\el$ that this is equal to
\[
\sum_{\dot\delta_S} b^{M}_{r,s,\el}(\dot\rho_S)s^G_M(\dot\delta_S,f),
\]
and summing over $M\in (\L)^0)$, we have that the contribution of the first term to \eqref{sorbel} equals $S^{G,0}_{r,s,\orb}(f,S)$ in \eqref{SG0}. In summary, we have that \eqref{sorbel} equals 
\[
S^{G,0}_{r,s,\orb}(f,S) - P^{G,0}_{r,s,\orb}(f,S),
\]
and the result follows.
\end{proof}

\begin{cor}
\label{corgeom}
If $c^G_\el(\dot\rho_S)$ vanishes for any admissible element $\dot\rho_S$ in the complement of $P_\el(G,S,\zeta)$ in $P^\F_\el(G,S,\zeta)$, then $c^G(\rho)$ vanishes for any admissible element $\rho$ in the complement of $P(G,V,\zeta)$ in $P^\F(G,V,\zeta)$.
\end{cor}

\section{Unramified spectral terms}
\label{urs}

\subsection{Mesoscopic $L$-functions}

We now turn to the spectral side. First let $G$ be a connected, reductive group over $F$, unramified outside a finite set of places $V$. We consider families
$
c=\{c_v: v\not\in V\}
$
where $c_v$ is a semisimple conjugacy class in the local $L$-group $^LG_v$ of $G_v$, whose image in the local Weil group $W_{F_v}$ is a Frobenius element. Let $\C(G^V,\zeta^V)$ be the set of families $c$ such that 
\ben
\item
the image of each $c_v$ under the projection $^LG_v \to {^LZ_v}$ gives the unramified Langlands parameter for $\zeta_v$, and \item
for any $\hat G$ invariant polynomial $A$ on $^LG$, we have $|A(c_v)|\le q^{r_A}_v$ for some $r_A>0$ and for all $v\not\in V$.
\een
The local components of $c$ determine unramified irreducible representations $\pi_v(c)$ of $G(F_v)$, hence an unramified representation $\pi^V(c) = \otimes_{v\not\in V} \pi_v(c)$ of $G(F^V)$. Let $\C_\text{aut}^V(G,\zeta)$ be the set of $c$ for which there exists an irreducible representation $\pi_V$ of $G(F_V)$ such that $\pi_V\otimes \pi^V(c) $ is an automorphic representation of $G(\A)$. 

Given a Levi subgroup $M$ of $G$ with dual group $\hat{M}$, there is a bijection $P\to \hat{P}$ from $\P(M)$ to the set $\P(\hat{M})$ of $\Gamma$-stable parabolic subgroups of $\hat{G}$ with Levi component $\hat{M}$. For any $P,Q\in\P(M)$, let $\rho_{Q|P}$ be the adjoint representation of $^LM$ on the Lie algebra of the intersection of unipotent radicals of $\hat{\bar{P}}$ and $\hat{Q}$. The $L$-functions $L(s,c,\rho_{Q|P})$ will be used to construct the unramified spectral terms. 

Let $M'$ stand for an elliptic mesoscopic datum $(M',\M',\xi'_M)$ of $M$ unramified outside of $V$. Recall that $\M'$ is a split extension of $W_F$ by $\hat{M}'$ that need not be $L$-isomorphic to $^LM'$. We therefore fix a central extension $\tilde{M}'$ of $M'$ by an induced torus $\tilde{C}'$ over $F$, together with an $L$-embedding $\tilde\xi':\M' \to {^L\tilde{M}'}$. If $W_F\to \M'$ is any section, the composition
\[
W_F\to \M' \stackrel{\tilde\xi'}{\to} {^L\tilde{M}'}\to {^L\tilde{C}'}
\]
is a global Langlands parameter that is dual to a character $\tilde{\eta}'$ of $\tilde{C}'(F)\bs\tilde{C}'(\A)$. We may and do assume that $\tilde{M}'$ and $\tilde\eta'$ are also unramified outside of $V$. 

Given $c'\in \mathscr C((\tilde{M}')^V,(\tilde{\zeta}')^V)$, the projection of $c'_v$ onto $^L\tilde{C}'_v$ for any $v\not\in V$ is the conjugacy class that corresponds to the Langlands parameter of the unramified representation $\tilde\eta'_v$. Thus $c' = \tilde\xi'_v(\mathfrak c'_v)$ for some semisimple conjugacy class $\mathfrak c'_v$ in $\M'_v$. Let us write $c_v = \xi'_{M,v}(\mathfrak c'_v)$ for the image of $\mathfrak c'_v$ in $^LM_v$, so that the family $c=\{c_v:v\not\in V\}$ belongs to $\mathscr C(M^V,\zeta^V)$. This gives a map 
\be
\label{CMV}
\mathscr C((\tilde{M}')^V,(\tilde{\zeta}')^V) \to \mathscr C(M^V,\zeta^V).
\ee
By Langlands' functoriality principle, we expect that the map \eqref{CMV} descends to a map of subsets $\mathscr C_\text{aut}^V(\tilde M',\tilde\zeta')\to \mathscr C^V_\text{aut}(M,\zeta).$ Since this is not known, we have to construct an auxiliary set.

Suppose that $\psi_\alpha:M\to M_\alpha$ is an inner twist over $F$ that is unramified outside of $V$. Let $(Z_\alpha,\zeta_\alpha)$ be the image of $(Z,\zeta)$ and let $\psi_\alpha^*: {^LM}_\alpha\to {^LM}$ be an $L$-isomorphism dual to $\psi_\alpha$. We assume inductively that for any elliptic mesoscopic datum $M'$ for $M$ that is proper in the sense that it is not equal to a quasisplit inner form of $M$, the set $\mathscr C^{V,\F}_\textnormal{aut}(\tilde{M}',\tilde\zeta')$ is defined. We then define $\mathscr C^{V,\F}_\textnormal{aut}(M,\zeta)$ to be the union over all such $M'$ of the images in $\mathscr C(M^V,\zeta^V)$ of $\mathscr C^{V,\F}_\textnormal{aut}(\tilde{M}',\tilde\zeta')$, together with the union over all $M_\alpha$ as above of the images in $\mathscr C(M^V,\zeta^V)$ of the sets $\mathscr C_\text{aut}^V(M_\alpha,\zeta_\alpha)$. 

Let $(Z(\hat{M})^\Gamma)^0$ be the identity component of the $\Gamma$-invariant elements in the center of $\hat{M}$. Let $a$ be a nontrivial character of $(Z(\hat{M})^\Gamma)^0$, and let $\rho_a$ be the representation of $^LM$ on the root space $\hat{\mathfrak g}_a$ of $a$ on the Lie algebra of $\hat{G}$. For any $c\in \mathscr C(M^V,\zeta^V)$, the mesoscopic $L$-function
\[
L_G(s,c,a) = L(s,c,\rho_a) 
\]
is an analytic function of $s$ in some right half plane, and is equal to 1 unless $a$ is a root of $(\hat{G},(Z(\hat{M})^\Gamma)^0)$. If $\Sigma(\hat{P})$ denotes the set of roots attached to a parabolic subgroup $P\in\P(M)$, we then have
\[
L(s,c,\rho_{Q|P}) = \prod_{a\in \Sigma(\hat{\bar{P}}))\cap \Sigma(\hat{Q})} L_G(s,c,a).
\]
We shall in fact be concerned with two smaller smaller parametrising set as follows. The first is taken from \cite[\S8]{STF1}. Define $\C^{V,\F}_\disc(G,\zeta) $ inductively as the union over all inner $K$-forms $G_1$ of $G^*$ of the sets $\C^V_\disc(G_1,\zeta_1)$ that occur in the discrete part of the trace formula, together with the union over all mesoscopic data $G'\in \F^0(G,V)$ of the images in $\C(G^V,\zeta^V)$ of the sets $\C^{V,\F}_\disc(\tilde{G}',\tilde\zeta')$. There is a canonical map from $\C((\tilde G')^V,(\tilde\zeta')^V))$ to $\C(G^V,\zeta^V)$ which takes $\C^{V,\F}_\disc(\tilde{G}',\tilde\zeta')$ to $\C^{V,\F}_\disc(G,\zeta).$ Finally, we define $\C_\prim^{V,\F}(M,\zeta)$ to be the complement of $\mathscr C^{V,\F}_\textnormal{disc}(M,\zeta)$ in $\C(M^V,\zeta^V)$.

We now introduce the following conjectural decomposition for the automorphic $L$-functions that appear in the normalising factors.

\begin{con}
\label{conjsp}
For any $c' \in \C((\tilde M')^V,(\tilde\zeta')^V$ with image $c\in \C(M^V,\zeta^V)$, there exist constants $\kappa' = \kappa(G')$ such that 
\be
\label{LGF}
L_G(s,c,a) = \prod_{G'\in \F_{M'}(G)} \kappa' L_{\tilde{G}'}(s,c',a'),
\ee
and $L_G(s,c,a)$ has meromorphic continuation to the complex plane.
\end{con}

\noindent This decomposition should be compared with that of \cite[Lemma 4]{endo}. There, the result relies on a combinatorial description of the analogous set $\E_{M^e}(G)$. We expect that a proof of the above will similarly rely on sufficient knowledge of $\F_{M'}(G)$ or, potentially, a decomposition of the root space $\hat\g_a$ in terms of $\hat\g'_a$ for each $G'$. For now, we shall assume the conjecture in what follows.

Finally, we introduce a family of functions $r^G_M(c,b) = r^G_M(c)b_M(c)$ as a minor variant of the one defined in \cite[\S5]{wstf}, in that here we are taking the test function \eqref{testf} and setting $b = u^V_S\times b^S$. (This makes no difference in the proofs in \cite{wstf}.) The function $r^G_M(c)$ is defined in terms of the $L$-functions $L(s,c,\rho_{Q|P})$ as in \cite[\S8]{STF1}. Then we have its stabilised form $s^G_M(c,b)$ as given in \cite[Proposition 5.2]{wstf}. Then we have the spectral analogue of the stable weighted fundamental lemma.

\begin{lem}
\label{urspeclem}
Assume Conjecture \ref{conjsp}. For each triple $(G,M,\zeta)$ and each $c\in \mathscr C^{V,\F}_\disc(M,\zeta)$, there is a function
\[
p^G_M(c_\lambda,b), \qquad \lambda\in \a^*_{M,Z,\mathbb C}
\]
that is analytic in some right half plane, such that for any elliptic mesoscopic datum $M'$ of $M$ and any $d'\in \mathscr C^{V,\F}_\textnormal{prim}(\tilde{M}',\tilde{\zeta}')$ with image $c\in \C^{V,\F}_\disc(M,\zeta)$, the identity
\[
s^G_M(c_\lambda, b) = \sum_{G'\in \F_{M'}(G)}\iota_{M'}(G,G')p^{\tilde{G}'}_{\tilde{M}'}(d'_\lambda,b')
\]
holds.
\end{lem} 


\begin{proof}
The proof follows the same structure as that of \cite[Proposition 5.2]{wstf} (also \cite[Theorem 5]{endo}). Let $A$ be a finite set of continuous characters on $(Z(\hat{M})^\Gamma)^0$, which we shall eventually take to be the set of roots of $(\hat{G},(Z(\hat{M})^\Gamma)^0).$ Following these, we have the slightly more general functions  $r^G_M(c_\lambda,A)$ and $s^G_M(c_\lambda,b,A)$. We then define inductively in the case $M' = M$,
\[
p^G_M(c_\lambda,b,A)  = s^G_M(c_\lambda,A) - \sum_{G'\in \F^0_M(G)}\iota(G,G')p^{G'}_M(c_\lambda,b,A).
\]
Now suppose that $c\in \C^{V,\F}_\disc(M,\zeta)$ be the image of an element $d'\in \C^{V,\F}_\prim(\tilde M',\tilde\zeta')$. Our goal is to show that 
\be
\label{pGM}
s^G_M(c_\lambda,b,A) = \sum_{G'\in \F_M(G)}\iota(G,G')p^{\tilde G'}_{\tilde M'}(d'_\lambda,b',A).
\ee
We proceed by induction on the cardinality of $A$. Suppose first that $A=\{a\}$. In this particular case, it can be deduced from the proof of \cite[Theorem 5]{endo}  that 
\[
s^G_M(c_\lambda,a) = |Z_a/ Z_a\cap Z(\widehat{\tilde G})^\Gamma|^{-1}r^G_M(c_\lambda,a),
\]
where $Z_a=\ker(a)$. In particular, if we define
\[
s_Q(\Lambda,c_\lambda,A) =   \prod_{a\in A\cap \Sigma(\hat Q)} |Z_a/ Z_a\cap Z(\widehat{\tilde G})^\Gamma|^{-1}r(c_\lambda,a)^{-1}r(c_{\lambda+\frac12\Lambda,a}),
\]
where $r(c_\lambda,a) =L_G(0,c_\lambda,a)L_G(1,c_\lambda,a)^{-1}$ as in \cite{endo}, then we have from the definitions that
\[
s^G_M(c_\lambda,b,a) =\lim_{\Lambda\to 0}\sum_{Q\in \P(M)}s^G_M(\Lambda,c_\lambda,a)b_M(\lambda)\theta_Q(\Lambda)^{-1}.
\]
Then by \eqref{LGF} we may express it as the logarithmic derivative relative to the coordinate of $\frac12\lambda$ defined by the unit vector in $\a^G_M$ defined by $a$,
\[
s^G_M(c_\lambda,b,a)= \sum_{G'\in \F_{M'}(G)} \kappa' s^{\tilde G'}_{\tilde M'}(c'_\lambda,b,a).
\]
It then suffices to define the function
\[
p^{\tilde G'}_{\tilde M'}(d'_\lambda,b,a') = \iota(G,G')^{-1}\kappa'  s^{\tilde G'}_{\tilde M'}(d'_\lambda,b,a).
\]
which establishes the base case. 

Now assume that $A$ is a disjoint union of two nonempty subsets $A_1$ and $A_2$. We assume inductively that \eqref{pGM} holds when $G$ is replaced by a proper Levi $L$ containing $M$.  We consider the product of $(G,M)$-families
\[
s_Q(\Lambda,c_\lambda,A) = s_Q(\Lambda,c_\lambda,A_1)s_Q(\Lambda,c_\lambda,A_2), \qquad Q\in \P(M),
\]
to which we can apply a splitting formula, which in turn can be derived using the same combinatorial proof as in \cite[Theorem 6.1(b)]{ArtTW}. It then follows that
\[
s^G_M(c_\lambda,b,A) = \sum_{L_1,L_2\in\L(M)}e^G_M(L_1,L_2)s^{L_1}_M(c_\lambda,b,A_1)s^{L_2}_M(c_\lambda,b,A_2).
\]
where $e^G_M(L_1,L_2)$ is defined in \cite[(6.1)]{ArtTW}. We assume inductively also that for each $G'\neq G$, the terms $p^{\tilde G'}_{\tilde M'}(d_\lambda',b',A')$ satisfy an appropriate splitting formula. Together this reduces the case of $A$ to that of $A_1$ and $A_2$.  Finally, taking $A$ to be the set of roots of $(\hat{G},(Z(\hat{M})^\Gamma)^0).$ The analytic behaviour of $p^G_M$ follow inductively from that of $s^G_M$.
\end{proof}

\subsection{Global spectral coefficients}

We now consider the spectral side of the stable trace formula. Recall that the stable trace formula takes the form
\[
 \sum_{M\in\L}|W^M_0||W^G_0|^{-1}\int_{\Phi(M,V,\zeta)}b^{M}_{r,s}(\phi)S_M(\phi,f)d\phi.
\]
The stable spectral coefficients are defined inductively by the formula
\[
a^{G}_{r,s}(\pi) = \sum_{G^e}\sum_{\phi^e}\iota(G,G^e)b^{\tilde{G}^e}_{r,s}(\phi^e)\Delta_G(\phi^e,\pi),
\]
with $G^e,\phi^e,$ and $\phi$ summed over $\E_\el(G,V),\Phi(\tilde{G}^e,V,\tilde{\zeta}^e)$ and $\Phi^\E(G,V,\zeta)$ respectively. Correspondingly, we define primitive spectral coefficients inductively by the formula
\be
\label{cgdef2}
b^{G}_{r,s}(\phi) = \sum_{G'}\sum_{\psi' \in \Psi((\tilde G'_V)^{\tilde Z'},\tilde\zeta'_V)}\iota(G,G')c^{\tilde{G}'}_{r,s}(\psi')\Theta_{\tilde \xi'}(\psi',\phi),
\ee
where the outer sum is now taken over $\F_\el(G,V)$.

We also recall the discrete variants, with $b^G_{r,s,\disc}(\dot\phi)$ defined inductively by
\[
a^{G}_{r,s,\disc}(\dot\pi) = \sum_{G^e}\sum_{\dot\pi^e}\iota(G,G^e)b^{\tilde{G}^e}_{r,s,\disc}(\dot\phi^e)\Delta_G(\dot\phi^e,\dot\pi)\]
for $\dot\pi\in \Pi_\disc^\E(G,\zeta)$ and $\dot\phi\in \Phi_\disc^\E(G,\zeta)$, and also
\[
b^G_{r,s,\disc}(\phi) = \sum_{c\in\mathscr C_\disc^V({G},\zeta)}b^G_{r,s,\disc}(\phi\times c)r_G(c,b)
\]
for $\phi\in\Phi^\E_\disc(G,V,\zeta)$, where $\phi\times c = \phi \times \phi^V(c)\in \Phi^\E(G(\A),\zeta)$ and $\phi^V(c)$ is the product over $v\not\in V$ of unramified Langlands parameters $\phi_v(c_v): W_{F_v}\to {^LG_v}$. 

Correspondingly, we define primitive spectral coefficients inductively by the formula
\[
b^{G}_{r,s,\disc}(\phi) = \sum_{G'\in \F_\el(G,V)}\iota(G,G')\sum_{\psi'}c^{\tilde{G}'}_{r,s,\disc}(\psi')\Theta_{\tilde \xi'}(\psi',\delta).
\]
and
\[
c^G_{r,s,\disc}(\psi) =  \sum_{d\in\mathscr C_\prim^V({G},\zeta)}c^G_{r,s,\disc}(\psi\times d)s_G(c,b),
\]
where again $\psi\in\Psi^\F_\disc(G,V,\zeta)$ and $\psi\times d = \psi \times \psi^V(d)\in \Psi^\F(G(\A),\zeta)$ analogously.

\subsection{The discrete and unitary parts }

Recall the discrete and unitary parts of the stable trace formula
\be
\label{sdisclem}
S^G_{r,s,\disc}(\dot{f}) = \sum_{\dot\phi\in\Phi^\E_\disc(G,\zeta)}b^{G}_{r,s,\disc}(\dot\phi){f}_{G}^\E(\dot\phi)
\ee
for $\dot f  = f \times b$, and
\be
\label{sedisclem}
S^G_{r,s,\unit}(f) = \int_{\Phi^\E(G,V,\zeta)}b^{G}_{r,s}(\phi)f_{G}^\E(\phi)d\phi,
\ee 
Define inductively
\[
S^G_{r,s,\disc}(\dot f)= \sum_{G' \in \F_\el(G,V)}\iota(G,G')\hat{P}^{\tilde{G}'}_{r,s,\disc}(\dot f') 
\]
and
\[
S^G_{r,s,\unit}(f)= \sum_{G' \in \F_\el(G,V)}\iota(G,G')\hat{P}^{\tilde{G}'}_{r,s,\unit}(f').
\]
as linear forms on $\SI(\tilde G',\tilde\zeta')$ and $\SI(\tilde G',V,\tilde\zeta')$, where we are inductively assuming that the linear forms $\hat{P}^{\tilde{G}'}_{r,s,\disc}$ and $\hat{P}^{\tilde{G}'}_{r,s,\unit}$ are primitive.

\begin{lem} 
\label{speclemc}
Let $\dot f \in \H(G,\zeta)$ and $f\in \H(G,V,\zeta)$. Then we have
\be
\label{pdisclem}
P^G_{r,s,\disc}(\dot{f}) = \sum_{\dot\psi\in \Psi^\F_\disc(G,\zeta)}c^{G}_{r,s,\disc}(\dot\psi)\dot{f}_{G}^{\F}(,\dot\psi).
\ee
If $P^G_{r,s,\disc}(\dot{f})$ is primitive, then $c_{r,s,\disc}(\dot\psi)$ is supported on $\Psi_2(G,V,\zeta)$. Also,
and
\be
\label{punitlem}
P^G_{r,s,\unit}(f) = \int_{\Psi^\F(G,V,\zeta)}c^{G}_{r,s}(\psi)f_{G}^\F(\psi)d\psi.
\ee
If $P^G_{r,s,\unit}(f)$ is primitive, then $c_{r,s}(\psi)$ is supported on $\Psi(G,V,\zeta)$.
\end{lem}

\begin{proof}
The proof is parallel to Lemma \ref{geomlemc}, and follows from the definitions above. 
\end{proof}

The identity \eqref{pdisclem} can be viewed as the primitisation of the term $M=G$.  Now define inductively linear forms $\hat{P}^{\tilde G'}_{r,s}$ on $P\I(\tilde G',V,\tilde\zeta')$ by the relation
\[
S^G_{r,s}(f) = \sum_{G' \in \F_\el^0(G,V)}\iota(G,G')\hat{P}^{\tilde G'}_{r,s}(f')  + P^G_{r,s}(f)
\]
and the inductive assumption that if $G$ is replaced by $G'\in \F_\el^0(G,V)$ then the analogue of $P^G_{r,s}$ is defined and primitive.

\begin{lem}
\label{unitspec}
The difference  $P^G_{r,s}(f) -P^G_{r,s,\unit}(f)$ is equal to
\begin{align*}
 \sum_{M\in\L^0}|W^M_0||W^G_0|^{-1}\sum_{M'\in\F_\el(M,V)}\iota(M,M')\int_{\Psi(\tilde M',V,\tilde\zeta')}c^{\tilde M'}_{r,s}(\psi')P^G_M(M',\psi',f)d\psi.
\end{align*}
If $P^G_M(M',\psi',f)$ vanishes for $M'\neq M$, then this simplifies to
\[
\sum_{M\in\L^0}|W^M_0||W^G_0|^{-1}\int_{\Psi(M,V,\zeta)}c^{M}_{r,s}(\psi)P^G_M(\psi,f)d\psi.
\]
\end{lem}

\begin{proof}
The proof is parallel to Lemma \ref{orbgeom}. 
Consider the difference 
\begin{align*}
&(S^G_{r,s}(f) - S^G_{r,s,\unit}(f)) - (P^G_{r,s}(f) - P^G_{r,s,\unit}(f))\\
&=\sum_{G' \in \F_\el^0(G,V)}\iota(G,G')(\hat{P}^{\tilde G'}(f') - \hat{P}^{\tilde G'}_\unit(f')).
\end{align*}
Assume inductively that the required formula holds for any $G' \in \F^0_\el(G,V)$, so that we can write the latter as 
\[
\sum_{G' \in \F_\el^0(G,V)}\iota(G,G') \sum_{R' \in (\L')^0}|W^{R'}_0||W^{G'}_0|^{-1}\int_{\Psi(\tilde R',V,\tilde\zeta')}c^{\tilde R'}(\psi')\hat{P}^{\tilde G'}_{\tilde R'}(\psi',f')d\psi'.
\]
By the same rearrangement argument as in the proof of Lemma \ref{orbgeom}, we see that this is equal to
\[
 \sum_{R \in \L^0}|W^{R}_0||W^{G}_0|^{-1} \sum_{R' \in \F_\el(R)}\iota(R,R')\int_{\Psi(\tilde R',V,\tilde\zeta')}c^{\tilde R'}(\psi')P_{R'}(\psi',f)d\psi',
\]
where 
\[
P_{R'}(\psi',f) = \sum_{G'\in \F_{R'}^0(G)}\iota_{R'}(G,G')\hat{P}^{\tilde G'}_{\tilde R'}(\psi',f')= S_R(\psi',f) - P^G_R(\psi',f)
\]
by the inductive definition.

Finally, using the definition \eqref{cgdef2} and expanding $S_R(\rho',f)$, we see that it is equal to the difference 
\[
 \sum_{M\in\L^0}|W^M_0||W^G_0|^{-1}\left(\int_{\Phi(M,V,\zeta)} b^M(\phi)S^G_M(\phi,f)d\phi - \int_{\Psi(M,V,\zeta)}c^{M}_{r,s}(\psi)P^G_M(\psi,f)\right)d\psi.
\]
But the first sum in parentheses gives $S^G_{r,s}(f) - S^G_{r,s,\unit}(f)$ by \cite[Proposition 5.5(b)]{wstf}, so it follows that the second sum gives $P^G_{r,s}(f) - P^G_{r,s,\unit}(f)$, which is what we want.

\end{proof}

We now arrive at the desired reduction.

\begin{thm}
\label{specprop}
Let $\psi\in \Psi^\F(G,V,\zeta)$. Then
\be
\label{cdiscdiff}
c^G_{r,s}(\psi) - c^G_{r,s,\disc}(\psi) =  \sum_{M\in\L^0}|W^M_0||W^G_0|^{-1} \sum_{d\in\mathscr C_\prim^{V,\F}({G},\zeta)} c^M_{r,s,\disc}(\psi_M\times d)p^G_M(d,b)
\ee
if $\psi\in\Psi(G,V,\zeta)$, and vanishes if it lies in its complement.
\end{thm}

\begin{proof}
The proof  is parallel to that of Theorem \ref{geomprop}. Consider 
\[
S^G_{r,s,\unit}(f) - S^G_{r,s,\disc}(f) = \int_{\Phi^\E(G,V,\zeta)}(b^G_{r,s}(\phi)-b^G_{r,s,\disc}(\phi))f^\E_G(\phi)d\phi.
\]
By \cite[Theorem 5.6(b)]{wstf}, it equals 
\be
\label{SG02}
S^{G,0}_{r,s,\unit}(f,S) = \sum_{M\in\L^0}|W^M_0||W^G_0|^{-1}\int b^{M}_{r,s,\disc}(\phi\times c)s^G_M(\dot \phi,f,b)d\phi,
\ee
where the integral is taken over $\dot\phi=\phi\times c$ in the product of $\Phi_\disc(M,V,\zeta)$ with $\mathscr C^{V,\F}_{\disc}({M},\zeta)$, and $s^G_M(\dot \phi,f,b)=f^M(\phi)s^G_M(c,b)$.

Also, consider the differences of  \eqref{punitlem} and \eqref{pdisclem},
\[
P^G_{r,s,\unit}(f) - P^G_{r,s,\disc}(f) = \int_{\Psi^\F(G,V,\zeta)}(c^G_{r,s}(\psi)-c^G_{r,s,\disc}(\psi))f^\F_G(\psi)d\psi.
\]
Assuming inductively that 
\[
\hat{P}^{\tilde G'}_{r,s,\unit}(f') - \hat{P}^{\tilde G'}_{r,s,\disc}(f') = \hat{P}^{\tilde G',0}_{r,s,\unit}(f')
\]
for any $G'\in \F^0_\el(G,V)$, and substituting the right-hand side of \eqref{cdiscdiff}
\[
\sum_{M\in\L^0}|W^M_0||W^G_0|^{-1}\int_{\Psi_\disc(M,V,\zeta)} \sum_{c\in\mathscr C^{V,\F}_{\disc}({M},\zeta)}c^{M}_{r,s,\disc}(\phi\times c)f^M(\phi)p^G_M(c,b),
\]
which again we rewrite as 
\[
P^{G,0}_{r,s,\unit}(f) = \sum_{M\in\L^0}|W^M_0||W^G_0|^{-1}\int c^{M}_{r,s,\disc}(\dot\psi)p^G_M(\dot\psi,f,b)d\dot\psi,
\]
where the integral is taken over elements $\dot\psi=\psi\times c$ in the product of $\Psi_\disc(M,V,\zeta)$ and $\mathscr C^{V,\F}_{\disc}({M},\zeta)$ relative to natural measures, and
\[
p^G_M(\dot\psi,f,b) = f^M(\psi)p^G_M(c,b).
\]
Then the required identity \eqref{cdiscdiff} is equivalent to showing that
\[
P^G_{r,s,\unit}(f) - P^G_{r,s,\disc}(f) = P^{G,0}_{r,s,\unit}(f).
\]

Then arguing as in the proof of Theorem \ref{geomprop}, the righthand side can be written as the difference of 
\[
\sum_{R\in (\L)^0}|W^R_0||W^{G}_0|^{-1}\sum_{R'\in \F_\el(R,V)}\iota(R,R')\int c^{\tilde R'}_\disc(\dot\psi')\sum_{G'\in \F_{R'}(G)}\iota_{R'}(G,G')\hat{p}^{\tilde G'}_{\tilde R'}(\psi',f',b'),
\] 
and $P^{G,0}_{r,s,\unit}(f)$. The first term gives
\[
\sum_{G'\in \F_{R'}(G)}\iota_{R'}(G,G')\hat{p}^{\tilde G'}_{\tilde R'}(c',b')f^{R'}(\psi'),
\]
then by taking $R = M$ and  Lemma \ref{conjsp} we can write the latter as
\[
s^G_M(c,b)f^{M'}(\psi') = s^G_M(c,b)f^{\F}(\psi)= s^G_M(\dot\psi,f,b).
\]
It follows then that its contribution is 
\[
\sum_{M\in (\L)^0}|W^M_0||W^{G}_0|^{-1}\sum_{M'\in \F_\el(M,V)}\iota(M,M')\int c^{\tilde M'}_{r,s,\disc}(\dot\psi') s^G_M(\dot\psi',f) d\psi,
\]
The remainder of the proof follows as in of Theorem \ref{geomprop}, and the result follows.
\end{proof}

\begin{cor}
\label{corspec}
If $c^G_\disc(\dot\psi)$ vanishes for any admissible element $\dot\psi$ in the complement of $\Psi_2(G,V,\zeta)$ in $\Psi^\F_2(G,V,\zeta)$, then $c^G(\psi)$ vanishes for any admissible element $\psi$ in the complement of $\Psi(G,V,\zeta)$ in $\Psi^\F(G,V,\zeta)$.
\end{cor}

Theorems \ref{geomprop} and \ref{specprop} together imply the reduction of the primitive expansions to expressions
\[
P_{r,s}(f) = \sum_{M\in\L}|W^M_0||W^G_0|^{-1}\sum_{\rho\in P(M,V,\zeta)}c^M_{r,s}(\delta)P_M(\rho,f)
\]
and 
\[
P_{r,s}(f) = \sum_{M\in\L}|W^M_0||W^G_0|^{-1}\int_{\Psi(M,V,\zeta)}c^M_{r,s}(\psi)P_M(\psi,f)d\psi
\]
for $f\in\H(G,V,\zeta)$. Of course, the true burden lies in showing the linear forms $P_M(\rho,f)$ and $P_M(\psi,f)$, also the global coefficients $c^M_{r,s}(\rho)$ and $c^M_{r,s}(\psi)$ are primitive.


\section{Further remarks}

We conclude with some provisional observations motivated by the endoscopic classification \cite{artend}, which we hope will guide future study. For the remainder of this paper we will let $F$ be a number field and $G$ a connected reductive group defined over $F$. Let $\pi$ be an automorphic representation of $G(\A)$. It is a restricted tensor product $\pi = \otimes_v \pi_v$ of irreducible representations of $G_v =G(F_v)$, unramified for almost all $v$. If $\pi_v$ is unramified over $F_v$ nonarchimedean, then $G(F_v)$ is also unramified, and the action of $W_{F_v}$ on $\hat{G}$ factors through the infinite cyclic quotient $W_{F_v}/I_{F_v} = \langle \text{Frob}_v\rangle$, where $I_{F_v}$ is the ineritia subgroup  with canonical generator Frob$_v$. The $\hat{G}$-orbit of homomorphisms $\phi_v\in\Phi(G_v)$ to which $\pi_v$ corresponds factors through the quotient 
\[
L_{F_v}/(I_{F_v}\times SU(2)) = W_{F_v}/I_{F_v}.
\]
The resulting mapping that sends $\pi_v$ to $c(\pi_v) = \phi_v(\text{Frob}_v)$ is a bijection from the set of unramified representations of $G(F_v)$, relative to any given hyperspecial maximal compact subgroup, and the set of semisimple $\hat{G}$-orbits in $^LG_v$ that project to Frob$_v$. Let $c_v(\pi)$ be the image of $c(\pi_v)$ in $^LG$ under the embedding of $^LG_v$ into $^LG$, canonical up to conjugation. Thus to any $\dot\pi$, we have a family of semisimple conjugacy classes 
\[
c^S(\pi) = \{c_v(\pi): v\not\in S\}
\]
in $^LG$, where $S$ is a finite set of places of $F$ outside of which $G$ is unramified. Let $\mathcal C_\aut^S(G)$ be the set of equivalence classes of such families of conjugacy classes $c^S$, where two families $c^S,(c_1)^S$ are equivalent if if $c_v = (c_1)_v$ for almost all $v$.

Let us temporarily suppose the existence of the automorphic Langlands group $L_F$ (an assumption stronger than Functoriality). It can be described as a locally compact extension
\[
1\to K_F\to L_F \to W_F
\]
of the global Weil group $W_F$ by some compact connected group $K_F$. The set $\Psi(G)$ of $L$-homomorphisms $\psi:L_F\times SU(2)\to {^LG}$ then parametrises the automorphic spectrum of $G(\A)$. In other words, it should in bijection with the direct limit
\[
\mathcal C_\aut(G) = \varinjlim_{S}\mathcal C^S_\aut(G),
\]
which we denote by $\psi\to c(\psi)$.
We can decompose $\psi$ uniquely into a tensor product $\mu\otimes \nu$ of irreducible representations of each factor. As usual, the assignment
\[
\phi_\psi: u \to \psi\left(u, \begin{pmatrix}|u|^{1/2}& 0 \\ 0 & |u|^{-1/2}\end{pmatrix}\right), \qquad u \in L_F
\]
associates an $L$-parameter $\phi_\psi \in \Phi(G)$ to any $A$-parameter $\psi\in \Psi(G)$.

Let $G'\in \F(G)$ with auxiliary datum $(\tilde G',\tilde\xi')$. Let $c'=(c')^S=\{c_v: v\not\in S\}$ be a family of conjugacy classes in $\G'$ whose image $\xi'(c')$ in $^LG$ equals $c$, and whose image $\tilde c' =\tilde\xi'(c')$ in $^L\tilde{G}'$ equals $c^S(\pi')$ for an automorphic representation $\pi'$ parametrised by $\Phi(\tilde{G}')$. Any $c'$ transfers to a family of conjugacy classes $c$ of $G$, but without functoriality we cannot yet say that $c$ lies in $\mathcal C_\aut^S(G)$. To sidestep this, we define a larger set
\[
\mathcal C_\A(G) = \varinjlim_{S}\mathcal C^S_\A(G) 
\]
of all equivalence classes of families $c^S$ of conjugacy classes in $^LG$ such that $c_v$ projects onto the Frobenius class in $W_{F_v}$ for all $v$. There is a canonical mapping from $\mathcal C_\A(\tilde G')$ to $\mathcal C_\A(G)$. In relation to Remark \ref{thick}, to any $c^S\in \mathcal C^S_\aut(G)$ and representation $r$ of $^LG$, we can associated the automorphic $L$-function $L(s,c^S,r)$. Assume that it has meromorphic continuation to $s=1$, then it follows from standard properties of $L$-functions on GL$(n)$ that
 \[
 \text{ord}_{s=1}(L(s,c^S,r)) = m(\pi,r) \ge [r:1_{^LG}],
 \]
where the right hand side denotes the multiplicity of the trivial representation of $^LG$ in $r$. We might call $c^S$ primitive if the inequality is an equality. But this spectral definition is difficult to employ in practice, so we prefer to call $c^S$ primitive if it is not an image of $(c')^S$ for any $G'\in \F(G)$. This motivates our construction of the set $\C^{V,\F}_{\prim}(G,\zeta)$ above.

Referring to \cite[\S3]{artend} for details, the $t$-discrete part of the invariant trace formula 
\[
I_{\disc,t}(f) = \sum_{M\in \L}|W^M_0||W^G_0|^{-1}\sum_{W(M)_\reg}|\det(w-1)_{\a^G_M}|^{-1}\tr(M_{P,t}(w,\chi)\I_{P,t}(\chi,f)),
\]
where in particular $\I_{P,t}(\chi,f))$ is the character of an induced representation of a parabolic $P$ with Levi $M$, composed of irreducible constituents $\pi$ whose archimedean infinitesimal character has norm $t$. Define $\mathcal C_\aut(G,\chi)$ to be the subset of classes in $\mathcal C_\aut(G)$ whose central characters $\chi$ are compatible with $\zeta$. Then for any such $c$, let $\I_{P,\pi}(\chi)$ be the subrepresentation of $\I_{P,t}(\chi)$ corresponding to $\pi$, and define
\[
\I_{P,t,c}(\chi,f) = \bigoplus_{\pi:c(\pi)=c}\I_{P,\pi}(\chi,f).
\]
This yields a decomposition
\[
I_{\disc,t}(f) =  \sum_{c\in \mathcal C_\A(G,\chi)}I_{\disc,t,c}(f).
\]
where we set $I_{\disc,t,c}(f)=0$ for $c$ in the complement of $\mathcal C_\aut(G,\chi)$, and 
\[
I_{\disc,t,c}(f)  = \sum_{c^S\to c}I_{\disc,t,c^S}(f),
\]
with the sum is taken over the preimage of $c$ in $\mathcal C_\aut(G,\chi)$. By \cite[Lemma 3.3.1]{artend}, a similar decomposition holds for $t$-discrete part of the stable trace formula $S_{\disc,t}(f)$, and moreover
\[
I_{\disc,t,c}(f)   = \sum_{G^e\in\E_\el(G)}\iota(G,G^e)\sum_{c^e\to c}\hat{S}^e_{\disc,t,c^e}(f^e),
\]
where $c^e$ runs over classes in $\mathcal C_\A(\tilde G^e,\tilde\chi^e)$ that map to $c$, where the endoscopic versions of the preceding objects are defined in the natural way. Analogous to this, it is then natural to ask whether there exist explicit coefficients $\iota(G,G')$ (replacing ours above) for $G'\in \F_\el(G)$ such that the decomposition
\[
S_{\disc,t,c}(f)   = \sum_{G'\in\F_\el(G)}\iota(G,G')\sum_{c'\to c}\hat{P}'_{\disc,t,c'}(f')
\]
holds. A priori, the pair $(G',c')$ need not exist uniquely, even up to equivalence, in which case the sum will have more than one nonzero contribution. These decompositions can be described in terms of parameters where the mapping $\psi\to c(\psi)$ is available, but the important observation here is that this last expression can be stated without assuming the existence of $L_F$ nor the meromorphic continuation of automorphic $L$-functions, and represents an identity to be proved. Still, these shows us how exactly the Arthur's question regarding the `functorial source' in \cite{artfunct} manifests in the primitive trace formula. Furthermore, we note that these important questions await us only after the primitisation of the trace formula.


\bibliography{BESL2}
\bibliographystyle{alpha}
\end{document}